\documentclass[a4paper,10pt]{amsart}

\usepackage{amsmath,amssymb,amsthm,mathtools}
\usepackage{enumitem,microtype}
\usepackage[dvipsnames]{xcolor}
\usepackage{tikz-cd}
\usetikzlibrary{arrows.meta,calc}
\usepackage[colorlinks=true,linkcolor=blue,anchorcolor=Periwinkle,
            citecolor=blue,urlcolor=Emerald,
            bookmarksnumbered=true,pdfencoding=auto,psdextra]{hyperref}
\hypersetup{
  pdftitle={Derived Hall algebras of graded quivers I},
  pdfauthor={Miantao Liu},
  pdfkeywords={Derived Hall algebra, graded quiver, quantum Serre relation, PBW basis}
}

\allowdisplaybreaks[2]
\numberwithin{equation}{subsection}
\theoremstyle{plain}
\newtheorem{theorem}{Theorem}[subsection]
\newtheorem{lemma}[theorem]{Lemma}
\newtheorem{proposition}[theorem]{Proposition}
\newtheorem{corollary}[theorem]{Corollary}
\newtheorem{remark}[theorem]{Remark}
\theoremstyle{definition}
\newtheorem{example}[theorem]{Example}

\newcommand{\A}{\mathcal A}
\newcommand{\D}{\mathcal D}
\newcommand{\HH}{\mathcal H}
\newcommand{\Z}{\mathbb Z}
\newcommand{\Iso}{\operatorname{Iso}}
\newcommand{\wtQ}{\widetilde Q}
\newcommand{\tw}{\mathrm{tw}}
\DeclareMathOperator{\grmod}{grmod}
\DeclareMathOperator{\rep}{rep}
\DeclareMathOperator{\per}{per}
\DeclareMathOperator{\gr}{gr}
\DeclareMathOperator{\Hom}{Hom}
\DeclareMathOperator{\Ext}{Ext}
\DeclareMathOperator{\Aut}{Aut}
\DeclareMathOperator{\Tot}{Tot}
\newcommand{\K}{\mathbb K}
\newcommand{\HA}{\HH_{\tw}(\A)}
\newcommand{\HD}{\HH_{\tw}(\D)}
\newcommand{\CA}{\mathcal C_{\tw}(\A)}
\newcommand{\CD}{\mathcal C_{\tw}(\D)}
\newcommand{\one}{\mathbf 1}
\newcommand{\dd}{\underline{\dim}}
\newcommand{\eps}{\varepsilon}
\newcommand{\qbin}[2]{\genfrac{[}{]}{0pt}{}{#1}{#2}_v}
\DeclareMathOperator{\End}{End}
\DeclareMathOperator{\supp}{supp}
\DeclareMathOperator{\im}{im}
\DeclareMathOperator{\coker}{coker}
\DeclareMathOperator{\htg}{ht}

\begin{document}

\title{Derived Hall algebras of graded quivers I}
\author{Miantao Liu}
\address{Yau Mathematical Sciences Center, Tsinghua University,
Beijing 100084, China}
\email{miantaoliu@mail.tsinghua.edu.cn}
\email{miantaoliu@imj-prg.fr}

\begin{abstract}
Let $k$ be a finite field and $Q$ a finite acyclic quiver with a
$\Z$-grading. We regard $kQ$ as a dg algebra with zero differential.
We give a filtration of the twisted derived Hall algebra of $\per(kQ)$ by the
total dimension of cohomology. The associated graded algebra is a
twist of the Ringel--Hall algebra of the graded covering quiver.
We determine the twist and give a presentation of the subalgebra
generated by the shifts of the simple modules. The homogeneous
relations are quantum Serre relations of the form studied by Ringel.
A nonzero constant term occurs precisely in the relations
between the classes of $S[r]$ and $S[r+1]$, where $S$ is
a simple $kQ$-module and $r\in\Z$.

If $Q$ is connected, the twisted derived Hall algebra of
$\per(kQ)$ is generated by the classes of the shifts of the
simple $kQ$-modules if and only if the underlying graph of
$Q$ is a Dynkin diagram or a cycle of nonzero signed degree $d$.
For $Q$ is a cycle and $d\ne0$, we construct PBW bases for the twisted derived Hall algebra
of $\per(kQ)$ using the results of Hou and Ye on the
Ringel--Hall algebras of type $A_\infty^\infty$.
For the graded gentle one-cycle
algebras of finite global dimension studied by Chen and Yang, we obtain
a presentation whenever $d\ne0$, including the case $|d|=1$.

Let $\HH$ be the twisted derived Hall algebra of $\per(kQ)$.
We show that the associated graded algebra of $\HH$ is a
braided Hopf algebra. Its comultiplication is a twist of
Green's comultiplication for the graded covering quiver.
Finally, we express the derived Hall numbers in terms of
ordinary Hall numbers obtain a
presentation of $\HH$ in terms of the primitive elements of
the Ringel--Hall algebra of the graded covering quiver.

\end{abstract}

\maketitle
\tableofcontents

\section{Introduction}\label{sec:introduction}

Let $k=\mathbb F_q$ be a finite field, let $v=\sqrt q$ and let
$\K=\mathbb Q(v)$. Let $Q$ be a finite acyclic quiver.
To each arrow $\alpha$ we assign a degree $a_\alpha\in\Z$.
We regard $kQ$ as a differential graded (dg) algebra with zero differential.
We are interested in the twisted derived Hall algebra
$\HH=\HD$ of the perfect derived category $\D=\per(kQ)$.

For each $i\in Q_0$, let $S_i$ be the simple right $kQ$-module
at $i$, concentrated in degree zero.
We wish to determine the relations among the elements $[S_i[r]]$,
where $i\in Q_0$ and $r\in\Z$, and to characterize the graded
quivers $Q$ for which these elements generate $\HH$.
Even for the Kronecker quiver, the answer to the second question depends
on the grading.
$\HH$ of the Kronecker quiver is
generated by the elements $[S_1[r]]$ and $[S_2[r]]$ if and only if $a_\alpha\ne a_\beta$.

\subsection{Hall algebras and quantum groups}

For a Dynkin quiver, Ringel \cite{Ringel} realized the positive part of
the corresponding quantized enveloping algebra by its Hall
algebra. For an arbitrary finite acyclic quiver, the Ringel--Green
theorem identifies the positive part with the composition algebra
\cite{Green,Ringel,Sch}. This is the subalgebra generated by the classes
of the simple modules. Green's formula relates multiplication and
comultiplication in the Hall algebra. Sevenhant and Van den Bergh
\cite{SV} used this formula to describe the full Hall algebra in terms
of a quantized generalized Kac--Moody algebra. The additional generators
are primitive elements. See also \cite{BG,BS}.

We use two constructions due to Ringel.
The first consists in twisting the multiplication of a
graded algebra by an integral bilinear form on its grading group.
 One can twist the multiplication by a power of $v$ \cite[Part~II, \S\,1]{RingelGreen}.
A pair of bilinear forms determines a multiplication on the tensor of the algebra \cite[Part~II, \S\,2]{RingelGreen}. 
Ringel studied the corresponding quantum Serre elements in \cite{RingelSerre}. 
We will identify the forms that occur in the study of $\HH$.

Kapranov \cite{Kapranov} introduced the lattice algebra of a hereditary
abelian category. To\"en \cite{Toen} defined the derived Hall algebra of
a dg category under suitable finiteness assumptions. Xiao and Xu
\cite{XX} gave a proof of associativity using triangles and the
octahedral axiom. If every arrow has degree zero, then $\D$ is the
bounded derived category of finite-dimensional right $kQ$-modules.
In this case To\"en's presentation \cite[Proposition~7.1]{Toen} uses
copies of the ordinary Hall algebra indexed by the integers. Lin
\cite{Lin} expressed the derived Hall numbers in this setting in terms
of ordinary Hall numbers. For a triangulated category generated by a
spherical object, a presentation was obtained by Keller, Yang and Zhou
\cite{KYZ}.

\subsection{The filtration and the twist}

Let $\A=\grmod(kQ)$. The category $\A$ is equivalent to the category
of finite-dimensional representations of the graded covering quiver
$\wtQ$. Its vertices are the pairs $(i,p)\in Q_0\times\Z$. For each arrow
$\alpha\colon i\to j$ of $Q$ there is an arrow from $(i,p)$ to
$(j,p+a_\alpha)$ for each $p\in\Z$. We write $\tau(i,p)=(i,p-1)$.
Under the equivalence, $\tau$ corresponds to the grading shift
$(\tau X)^p=X^{p+1}$.

By totalization \cite{CY1,KY}, every object of $\D$ is isomorphic
to its cohomology with zero differential. Thus the Hall bases of
$\HA$ and $\HH$ are indexed by the same set. The functor
$\iota\colon\A\to\D$ sending $X$ to $(X,0)$ need not be full.
For example, an arrow of degree one gives a nonzero morphism between
distinct simple modules in $\D$ which induces zero on cohomology
(Example~\ref{ex:degree-one-arrow}).

For $M\in\D$, let $\lambda(M)=\dim_k H^*(M)$. The subspaces
\[
 F_a\HH=\operatorname{span}_{\K}\{[M]\mid\lambda(M)\leq a\}
\]
form a multiplicative filtration. Let $\sigma_X$ denote the image of
$[X]$ in degree $\lambda(X)$ of $\gr_F\HH$.
Our convention is that the first factor in an ordinary Hall product
corresponds to the submodule. The corresponding triangles have the form
$X\to M\to Y\to X[1]$.

We write $\chi_0$ and $\chi_\D$ for the Euler forms of $\A$ and $\D$.
For $x=\dd\,X$ and $y=\dd\,Y$, we assume
\[
 P(x,y)=\sum_{b<0}(-1)^b\chi_0(X,\tau^bY).
\]
The main point of the comparison is the equality
\[
 F_{X,Y}^M=q^{P(x,y)}g_{X,Y}^M
 \qquad\text{if }\lambda(M)=\lambda(X)+\lambda(Y).
\]
Here $F_{X,Y}^M$ and $g_{X,Y}^M$ are the derived and ordinary Hall
numbers, respectively. By the definitions of the multiplications in $\HA$ and $\HD$, we obtain
the bicharacter
\[
 \beta(x,y)=q^{P(x,y)}v^{\chi_\D(y,x)-\chi_0(y,x)}.
\]
As our first result, in Theorem~\ref{thm:associated-graded-hall}, we establish
an isomorphism of graded algebras
\[
 \Theta\colon\HA^\beta\xrightarrow{\ \sim\ }\gr_F\HH,
 \qquad u_X\longmapsto\sigma_X.
\]
The product of two homogeneous elements of degrees $x$ and $y$ in
$\HA^\beta$ is their product in $\HA$ multiplied by $\beta(x,y)$.
Thus the comparison of Hall numbers determines the bilinear form in
Ringel's construction. If $Q$ is nonempty, $\beta$ does not factor
through the natural map $K_0(\A)\to K_0(\D)$
(Proposition~\ref{prop:bicharacter-K0}).

\subsection{Generators and relations}

For $c=(i,p)$, let $S_c$ be the simple representation at $c$.
In $\D$ we have $S_c\cong S_i[-p]$. Let $z_c=[S_c]$ and let $\CD$
be the subalgebra of $\HH$ generated by the $z_c$.
Let $\CA$ denote the composition algebra of $\A$.
We show that $\Theta$ restricts to an isomorphism
$\CA^\beta\simeq\gr_F\CD$ and give a presentation of $\CD$
(Proposition~\ref{prop:lifted}).
The homogeneous relations in this presentation are obtained from the quantum Serre
relations by twisting. We compare them with Ringel's Serre elements
in Remark~\ref{rem:ringel-serre}. 
All the relations in this presentation are homogeneous
except those between $z_c$ and $z_{\tau c}$.
For each $c\in\wtQ_0$, the latter relation takes the form
\[
 z_cz_{\tau c}-q^{-1}z_{\tau c}z_c
 =\frac{v^{-1}}{q-1}\one .
\]
The constant term comes from the triangle
$S_c\to0\to S_c[1]\xrightarrow{1}S_c[1]$.

It follows that $\CD=\HH$ if and only if every finite full subquiver
of $\wtQ$ is a disjoint union of Dynkin quivers. For connected $Q$,
Theorem~\ref{thm:graph} gives the following classification.
The underlying graph of $Q$ is a Dynkin diagram, or it is a cycle
$C$ with $d(C)\ne0$. Here $d(C)$ denotes the signed sum of the degrees of the
arrows on $C$. For a fixed orientation of $C$, the degree
of an arrow is taken with a positive sign if its orientation agrees with that of $C$ and with a negative sign otherwise.
Chen and Yang \cite{CY1,CY2} studied graded gentle one-cycle algebras.
In the case of finite global dimension,
They reduce the problem to the case of a graded quiver
consisting of two directed paths with the same source
and the same target.
$d$ of their degrees agrees with $d(C)$ up to sign. 
For $|d|\geq 2$, Chen and Yang gave a presentation of
the derived Hall algebra by generators and relations
of Serre type \cite[Theorems~1.1(a) and~4.1]{CY2}. 
Throughout this paper, we use the Hall multiplication
twisted by the Euler form.
For any acyclic orientation of a cycle $C$, we obtain
a presentation whenever $d(C)\ne0$.
This includes the case $|d(C)|=1$.

For $|d(C)|=1$, the covering quiver $\wtQ$ is connected.
We verify the relations for each pair of distinct vertices
of $\wtQ$.
For the pair $S_i[r]$ and $S_i[r+1]$, the relation
contains a nonzero constant term, which we compute
using To\"en's formula.

If the underlying graph of $Q$ is a cycle $C$ with
$d(C)\ne0$, each connected component of $\wtQ$ is of type
$A_\infty^\infty$. Using the results of Hou and Ye
\cite{HY1,HY2} and the isomorphism $\Theta$, we construct
PBW bases of $\HH$ in terms of the interval representations
of $\wtQ$ (Theorem~\ref{thm:pbw-derived}).

\subsection{Green's comultiplication and the full Hall algebra}

Let $\Delta_0$ denote the comultiplication on $\HA$
introduced by Green \cite{Green}.
For $f\in\HA$, we define $\Delta_\beta(f)$ by
\[
 (\Delta_\beta f)_{x,y}
 =\beta(x,y)^{-1}(\Delta_0 f)_{x,y},
\]
where the subscripts denote the component of bidegree $(x,y)$.
Via the isomorphism $\Theta$, we obtain a braided Hopf
algebra structure on $\gr_F\HH$
(Theorem~\ref{thm:green-graded}).

On the other hand, if $Q_0\ne\varnothing$, neither $\CD$
nor $\HH$ admits a one-dimensional representation
(Proposition~\ref{prop:no-counit}).
In particular, neither algebra admits a bialgebra structure
with its given multiplication.

We also use Green's comultiplication to determine the terms
of lower degree in the product $[X]*[Y]$.
Consider a triangle
\[
 X\xrightarrow{f}M\longrightarrow Y\longrightarrow X[1]
\]
in $\D$. Let $U=\ker H^*(f)$. Then
\[
 \lambda(M)=\lambda(X)+\lambda(Y)-2\dim_k U.
\]
By fixing the isomorphism classes of the kernel, image
and cokernel of $H^*(f)$, we express each derived Hall
number as a linear combination of products of three Hall
numbers of $\A$ (Theorem~\ref{thm:all-coefficients}).

Let $L\colon\HA\to\HH$ be the linear isomorphism
given by $u_X\mapsto[X]$.
For homogeneous primitive elements $f,g\in\HA$ of degrees
$x,y$, respectively, the formula simplifies to
\[
 L(f)*L(g)
 =
 L(f*_\beta g)
 +v^{\chi_\D(y,x)}q^{-P(x,x)}(\tau f,g)_G\one,
\]
where $(-,-)_G$ denotes Green's pairing
on $\HA$.

Combining this identity with the theorem of Sevenhant
and Van den Bergh \cite{SV}, we obtain a presentation
of $\HH$ for an arbitrary finite acyclic graded quiver
$Q$ (Theorem~\ref{thm:cuspidal}).
The generators are the images under $L$ of a homogeneous
orthogonal basis of the space of primitive elements of $\HA$.
We describe the additional generators and relations for
the Kronecker quiver with both arrows of degree zero
in Example~\ref{ex:kronecker}.

\section{Graded modules, totalization and Euler forms}
\label{sec:graded-euler}

We keep the notation of the introduction. We first describe $\A$ by
means of the covering quiver. We then express the Euler form of $\D$
in terms of the Euler form of $\A$ and the grading shift.

\subsection{Graded modules and the covering quiver}
The objects of $\A$ are the finite-dimensional graded right $kQ$-modules.
The morphisms are the $kQ$-linear maps of degree zero. Since $kQ$ is
finite-dimensional, these objects are precisely the finitely presented
graded right $kQ$-modules.
We use $e_i\alpha=\alpha=\alpha e_j$ for an arrow $\alpha\colon i\to j$.
We denote by $X_i^p=X^p e_i$, right multiplication by $\alpha$
induces a map $X_\alpha\colon X_i^p\to X_j^{p+a_\alpha}$.
Our convention for the grading shift is
$(X\langle b\rangle)_i^p=X_i^{p+b}$.

The graded covering quiver $\wtQ$ has vertex set $Q_0\times\Z$.
For each arrow $\alpha\colon i\to j$ of degree
$a_\alpha$ and each $p\in\Z$, it has an arrow
\[
 (\alpha,p):  (i,p)\longrightarrow(j,p+a_\alpha).
\]
Let $\rep_k^b(\wtQ)$ denote the category of representations $V$ of
$\wtQ$ such that $\sum_{c\in\wtQ_0}\dim_k V_c<\infty$.
For $X\in\A$, let $F(X)_{(i,p)}=X_i^p$ and
\[
  F(X)_{(\alpha,p)}
  =X_\alpha|_{X_i^p}\colon
  X_i^p\longrightarrow X_j^{p+a_\alpha}.
\]
This is the construction of \cite[Lemma~2.4]{CY1} applied to
$Q^{\mathrm{op}}$, since Chen and Yang multiply paths in the opposite
order. We obtain a $k$-linear equivalence of abelian categories
\begin{equation}\label{eq:graded-cover}
  F\colon\A\xrightarrow{\ \sim\ }\rep_k^b(\wtQ).
\end{equation}
A quasi-inverse is given by sending a representation
$V$ of $\wtQ$ to the graded representation $X$ of $Q$
defined by
\[
  X_i=\bigoplus_{p\in\Z}V_{(i,p)},
  \qquad
  X_\alpha=\bigoplus_{p\in\Z}V_{(\alpha,p)}.
\]
We use \eqref{eq:graded-cover} to identify the two categories.
Thus $X_c=X_i^p$ for $c=(i,p)$. Let $S_c$ be the simple representation
at $c$ and $P_c$ its projective cover. The paths in $\wtQ$ starting at
$c$ are in bijection with the paths in $Q$ starting at $i$. Since $Q$
is finite and acyclic, $P_c$ is finite-dimensional.

For each $X\in\A$ we have the standard projective resolution
\begin{equation}\label{eq:cover-resolution}
  0\longrightarrow
  \bigoplus_{\gamma\colon c\to d} X_c\otimes_k P_d
  \longrightarrow
  \bigoplus_{c\in\wtQ_0}X_c\otimes_k P_c
  \longrightarrow X\longrightarrow0.
\end{equation}
Here and below $\gamma$ ranges over the arrows of $\wtQ$.
Indeed, the full subquiver on the endpoints of paths starting in
$\supp X$, including paths of length zero, is finite. 
Every path in $\wtQ$ starting at a vertex of this subquiver
lies entirely in the subquiver.
Let $Q'$ be the full subquiver of $\wtQ$ on the vertices
reachable from $\supp X$. Since $Q$ is finite and acyclic,
$Q'$ is finite. Every path starting in $Q'$ lies in $Q'$.
Thus \eqref{eq:cover-resolution} restricts to the standard
projective resolution of $X|_{Q'}$ by
\cite[Proposition~1.4.1]{Brion} and is zero at each vertex
outside $Q'$. Hence it is exact. In particular, $\A$ is hereditary. 
\begin{corollary}\label{cor:euler-form}
For $X,Y\in\A$, there is a natural exact sequence
\[
\begin{aligned}
  0\longrightarrow\Hom_\A(X,Y)
  &\longrightarrow\bigoplus_{c\in\wtQ_0}\Hom_k(X_c,Y_c)\\
  &\longrightarrow\bigoplus_{\gamma\colon c\to d}\Hom_k(X_c,Y_d)
  \longrightarrow\Ext^1_\A(X,Y)\longrightarrow0.
\end{aligned}
\]
Consequently, the Euler form of $\A$ is given by
\begin{equation}\label{eq:euler1}
\begin{aligned}
 \chi_0(X,Y)
 &:=\dim_k\Hom_\A(X,Y)-\dim_k\Ext^1_\A(X,Y)\\
 &=\sum_{c\in\wtQ_0}\dim_k X_c\dim_k Y_c
   -\sum_{\gamma\colon c\to d}\dim_k X_c\dim_k Y_d.
\end{aligned}
\end{equation}
For $c,d\in\wtQ_0$ we have $\dim_k\Hom_\A(S_c,S_d)=\delta_{cd}$.
The dimension of $\Ext^1_\A(S_c,S_d)$ is the number of arrows
from $c$ to $d$. In particular,
\begin{equation}\label{eq:euler2}
 \chi_0(S_c,S_d)=\delta_{cd}-\#\{\gamma\in\wtQ_1\mid\gamma\colon c\to d\}.
\end{equation}
\end{corollary}

\begin{proof}
Apply $\Hom_\A(-,Y)$ to \eqref{eq:cover-resolution} and use
$\Hom_\A(X_c\otimes_k P_d,Y)\cong\Hom_k(X_c,Y_d)$.
Taking the alternating sum of the dimensions gives \eqref{eq:euler1}.
The remaining assertions follow by taking $X=S_c$ and $Y=S_d$.
\end{proof}

\subsection{Grading shifts and totalization}
For $X,Y\in\A$ and $b\in\Z$, let
\[
  h_b(X,Y)=\dim_k\Hom_\A(X,Y\langle b\rangle),\qquad
  e_b(X,Y)=\dim_k\Ext^1_\A(X,Y\langle b\rangle).
\]
We use the notation
\begin{equation}\label{eq:shifted-euler}
  \chi_b(X,Y):=\chi_0(X,Y\langle b\rangle)
             =h_b(X,Y)-e_b(X,Y).
\end{equation}
We write $\dd\,X=(x_{i,p})$ with $x_{i,p}=\dim_k X_i^p$,
and similarly for $Y$. Applying \eqref{eq:euler1} to $X$ and $Y\langle b\rangle$ gives
\begin{equation}\label{eq:internal-euler}
  \chi_b(X,Y)
  =\sum_{i\in Q_0}\sum_{p\in\Z}x_{i,p}y_{i,p+b}
  -\sum_{\alpha\colon i\to j\,\text{in }Q}\ \sum_{p\in\Z}
   x_{i,p}y_{j,p+a_\alpha+b}.
\end{equation}
Indeed, the target of $(\alpha,p)$ is $(j,p+a_\alpha)$, where the
component of $Y\langle b\rangle$ is $Y_j^{p+a_\alpha+b}$.
Thus each $\chi_b$ is bilinear in the graded dimension vectors.
Since $X$ and $Y$ have finite support in $\wtQ$,
it follows from Corollary~\ref{cor:euler-form} that
\[
 h_b(X,Y)=e_b(X,Y)=0
 \qquad\text{for all but finitely many }b\in\Z.
\]

We identify $K_0(\A)$ with the lattice $\Lambda$ of dimension vectors.
We denote by $e_c=\dd\,S_c$ and let
\[
 \Lambda=\bigoplus_{c\in\wtQ_0}\Z e_c,\qquad
 \Lambda^+=\bigoplus_{c\in\wtQ_0}\mathbb N e_c,\qquad
 \htg(x)=\sum_{c\in\wtQ_0}x_c .
\]
Here $0\in\mathbb N$. We use $\tau$ for the functor $\langle1\rangle$,
the automorphism $(i,p)\mapsto(i,p-1)$ of $\wtQ$ and the induced
automorphism of $\Lambda$. Thus $\dd\,(\tau X)=\tau(\dd\,X)$.
Let $j\colon\A\to\mathcal D^b(\A)$ send a graded module to the stalk
complex concentrated in degree zero. Let $\Sigma$ denote the suspension
of $\mathcal D^b(\A)$ and let $G=\Sigma\circ\langle-1\rangle$.
Let $\Tot$ be the totalization functor of \cite[Section~5.1]{KY}.
It induces a $k$-linear equivalence
\[
 \overline{\Tot}\colon\mathcal D^b(\A)/G
       \xrightarrow{\ \sim\ }\D
\]
by \cite[Theorem~5.1(e)]{KY}. For the triangle structure, see also
\cite[proof of Theorem~5.1]{CY1}. Let $p_G$ denote the projection
onto the orbit category. We denote by
\[
 \iota=\overline{\Tot}\circ p_G\circ j\colon\A\longrightarrow\D .
\]
Explicitly, $\iota$ sends $X$ to the dg module $(X,0)$ and a graded
map $f$ of degree zero to the class of the corresponding dg map.
On a stalk complex in degree zero the signs in the definition of
$\Tot$ are trivial. We use the suspension of right dg modules with
unchanged right action and differential $-d$. In particular,
$H^*(M[1])=\tau H^*(M)$. A short exact sequence in $\A$ gives a
short exact sequence of dg modules and hence a triangle in $\D$.

\begin{lemma}\label{lem:totalization}
For $X,Y\in\A$, $M\in\D$ and $r\in\Z$, the following assertions hold.
\begin{enumerate}
\item[(a)] $\iota(X\langle r\rangle)\cong(\iota X)[r]$.
\item[(b)] $M\cong\iota H^*(M)$. In particular, $\iota$ induces a
bijection on isomorphism classes
\[
\Iso(\A)\xrightarrow{\quad\sim \quad} \Iso(\D).
\]
\item[(c)] There is a natural isomorphism
\begin{equation}\label{eq:derived-graded-hom}
 \Hom_\D(\iota X,(\iota Y)[r])
 \cong\Hom_\A(X,Y\langle r\rangle)
       \oplus\Ext^1_\A(X,Y\langle r-1\rangle).
\end{equation}
Under this isomorphism, $H^*$ is the projection onto the first summand.
\end{enumerate}
\end{lemma}

\begin{proof}
Assertion~(a) follows from the definition of totalization.
For~(b), we denote by $M\cong\Tot C$ with $C\in\mathcal D^b(\A)$.
Since $\A$ is hereditary, $C\cong\bigoplus_i\Sigma^{-i}H^i(C)$.
By~(a), $M\cong\iota(\bigoplus_i H^i(C)\langle-i\rangle)$.
Now $H^*\iota=\operatorname{Id}_\A$, which proves~(b).
For~(c), we identify $\A$ with its image under $j$. By~(a) and the
definition of the orbit category, we have
\[
\begin{aligned}
 &\Hom_{\D}(\iota X,(\iota Y)[r])\\
 \cong{}&
 \bigoplus_{n\in\Z}
 \Hom_{\mathcal D^b(\A)}
 (X,G^n(Y\langle r\rangle))\\
 \cong{}&
 \bigoplus_{n\in\Z}
 \Hom_{\mathcal D^b(\A)}(X,\Sigma^nY\langle r-n\rangle)\\
 \cong{}&
 \Hom_{\A}(X,Y\langle r\rangle)
 \oplus
 \Ext^1_{\A}(X,Y\langle r-1\rangle).
\end{aligned}
\]
Since $\A$ is hereditary, only $n=0,1$ contribute.
For $n=0$, taking cohomology recovers the original graded map.
For $n=1$, we represent an extension class $\xi$ by
\[
0\to Y\langle r-1\rangle\to E\xrightarrow{p}X\to0.
\]
Applying totalization to the associated triangle gives
\[
 (\iota Y)[r-1]\longrightarrow\iota E
 \xrightarrow{\iota(p)}\iota X
 \xrightarrow{\delta_\xi}(\iota Y)[r].
\]
The connecting map $\delta_\xi$ induces zero on cohomology since
$H^*(\iota(p))=p$ is surjective. The assignment $\xi\mapsto\delta_\xi$
is natural and $k$-linear. If $\delta_\xi=0$, the triangle splits. A section of $\iota(p)$
then gives a section of $p$ on taking cohomology. Thus $\xi=0$,
which proves injectivity.
By the dimension formula above and the splitting given by $\iota$,
these connecting maps exhaust the kernel of $H^*$. We use this
identification of the second summand in \eqref{eq:derived-graded-hom}.
\end{proof}

\begin{corollary}\label{cor:automorphism}
For $X,Y\in\A$, there is a natural split exact sequence
\begin{equation}\label{eq:degree-zero-projection}
 0\longrightarrow\Ext^1_\A(X,Y\langle-1\rangle)
 \longrightarrow\Hom_\D(\iota X,\iota Y)
 \xrightarrow{H^*}\Hom_\A(X,Y)\longrightarrow0.
\end{equation}
Each fibre of $H^*$ has cardinality $q^{e_{-1}(X,Y)}$. In particular,
\begin{equation}\label{eq:derived-automorphism-count}
 |\Aut_\D(\iota X)|=q^{e_{-1}(X,X)}|\Aut_\A(X)|.
\end{equation}
\end{corollary}
\begin{proof}
Take $r=0$ in Lemma~\ref{lem:totalization}(c).
The splitting is induced by $\iota$. For $Y=X$,
a lift is invertible precisely when its image
under $H^*$ is invertible.
\end{proof}

\subsection{The Euler form of the perfect derived category}
From now on we omit $\iota$ when viewing graded modules as objects of
$\D$. By Lemma~\ref{lem:totalization}(c),
\begin{equation}\label{eq:derived-hom-dimension}
 \dim_k\Hom_\D(X,Y[r])=h_r(X,Y)+e_{r-1}(X,Y).
\end{equation}
In To\"en's formula we shall also need the contribution of the
negative shifts. For $X,Y\in\A$, let
\begin{equation}\label{eq:P}
 P(X,Y):=\sum_{b<0}(-1)^b\chi_b(X,Y).
\end{equation}

\begin{proposition}\label{prop:graded-euler-forms}
For any $X,Y\in\A$, the Euler form of $\D$ is given by
\begin{equation}\label{eq:total-euler}
\begin{aligned}
 \chi_\D(X,Y)
 &:=\sum_{r\in\Z}(-1)^r
 \dim_k\Hom_\D(X,Y[r])\\
 &=\sum_{b\in\Z}(-1)^b\chi_b(X,Y).
\end{aligned}
\end{equation}
Moreover, we have
\begin{equation}\label{eq:negative-euler-sum}
 \sum_{r<0}(-1)^r\dim_k\Hom_\D(X,Y[r])
 =P(X,Y)-e_{-1}(X,Y).
\end{equation}
In particular, both $\chi_\D$ and $P$ are bilinear
in the graded dimension vectors of $X$ and $Y$.
\end{proposition}

\begin{proof}
All sums below are finite by \eqref{eq:internal-euler} and
Corollary~\ref{cor:euler-form}. We omit $X,Y$ from the notation.
By \eqref{eq:derived-hom-dimension} and \eqref{eq:shifted-euler},
\[
 (-1)^r\dim_k\Hom_\D(X,Y[r])
 =(-1)^r\chi_r+(-1)^re_r-(-1)^{r-1}e_{r-1}.
\]
Summing over $r\in\Z$, we see that the last two sums cancel.
This proves \eqref{eq:total-euler}. For negative $r$ we have
\[
 \sum_{r<0}(-1)^re_r-\sum_{r<0}(-1)^{r-1}e_{r-1}
 =\sum_{b<0}(-1)^be_b-\sum_{b\leq-2}(-1)^be_b=-e_{-1}.
\]
This gives \eqref{eq:negative-euler-sum}. By \eqref{eq:internal-euler},
each $\chi_b$ is bilinear in the graded dimension vectors.
The same is therefore true of $\chi_\D$ and $P$.
\end{proof}

We will also denote by $\chi_b(x,y)$, $\chi_\D(x,y)$ and $P(x,y)$ for
the corresponding forms on $\Lambda$. We have
$\chi_b(x,y)=\chi_0(x,\tau^b y)$ and
$\chi_\D(\tau x,y)=\chi_\D(x,\tau y)=-\chi_\D(x,y)$.

\begin{example}\label{ex:degree-one-arrow}
Let $Q=K_{2,2}$ with arrow degrees $(0,0,0,1)$ as indicated
below. In this example $P_1$ and $Q_1$ denote vertices.
\[
 \begin{tikzcd}[column sep=large,row sep=small]
 &P_1\arrow[dr,"0"]&\\
 S\arrow[ur,"0"]\arrow[dr,"0"']&&T.\\
 &Q_1\arrow[ur,"1"']&
 \end{tikzcd}
\]
The covering quiver is the union of the paths
\[
 (T,p+1)\longleftarrow (Q_1,p)\longleftarrow(S,p)
 \longrightarrow(P_1,p)\longrightarrow(T,p)
 \qquad(p\in\Z).
\]
Let $X=S_{(Q_1,0)}$ and $Y=S_{(T,0)}$.
The lift starting at $(Q_{1},0)$ ends at $(T,1)$, which
is the support of $Y\langle-1\rangle$. By \eqref{eq:euler2},
\[
 \chi_b(X,Y)=-\delta_{b,-1},\qquad
 \chi_0(X,Y)=0,\qquad
 \chi_\D(X,Y)=P(X,Y)=1.
\]
Indeed, we have $e_{-1}(X,Y)=1$ and $\Hom_\D(X,Y)\cong k$,
although $\Hom_\A(X,Y)=0$.
\end{example}

\section{The filtration by total cohomology dimension}
\label{sec:filtration}

\subsection{The two Hall multiplications}

Throughout the paper, the first factor in an ordinary Hall product
corresponds to the submodule. For $X,Y,M\in\A$ let
\[
 g_{X,Y}^M=\#\{U\subseteq M\mid U\cong X,\ M/U\cong Y\},
\]
where $U$ runs through the graded submodules of $M$.
For $X,Y\in\D$, let
\[
 \{X,Y\}
 :=
 \prod_{i>0}
 |\Hom_\D(X,Y[-i])|^{(-1)^i}
 =
 \prod_{r<0}
 |\Hom_\D(X,Y[r])|^{(-1)^r}.
\]
By \eqref{eq:derived-hom-dimension}, all but finitely
many factors in the above product are equal to one.
For $X,Y,M\in\D$, let $\Hom_\D(X,M)_Y$ denote the
set of morphisms from $X$ to $M$ whose cones are
isomorphic to $Y$. By To\"en's formula
\cite[Proposition~5.1]{Toen}, the derived Hall number
$F_{X,Y}^M$ is given by
\begin{equation}\label{eq:toen-euler}
 F_{X,Y}^M
 =
 \frac{|\Hom_\D(X,M)_Y|}{|\Aut_\D(X)|}
 \frac{\{X,M\}}{\{X,X\}}.
\end{equation}
For $X,Y\in\A$, the equality $|V|=q^{\dim_k V}$ for finite-dimensional
$k$-spaces $V$ and \eqref{eq:negative-euler-sum} give
\begin{equation}\label{eq:leading-cancellation}
 q^{e_{-1}(X,Y)}\{X,Y\}=q^{P(X,Y)}.
\end{equation}
The twisted Ringel--Hall algebra $\HA$ has a $\K$-basis consisting of
one element $u_X$ for each isomorphism class $[X]$ in $\A$.
The twisted derived Hall algebra $\HH=\HD$ has basis the isomorphism
classes $[X]$ in $\D$. The multiplications are given by
\[
 \begin{aligned}
 u_X *_0 u_Y &= v^{\chi_0(Y,X)}\sum_{[M]}g_{X,Y}^M u_M,\\
 [X]*[Y] &= v^{\chi_\D(Y,X)}\sum_{[M]}F_{X,Y}^M[M].
 \end{aligned}
\]
The order of $X$ and $Y$ in the Euler forms agrees with
our convention for Hall multiplication.
Both sums are finite since $\Ext^1_\A(Y,X)$ and
$\Hom_\D(Y,X[1])$ are finite.

We denote by $\cdot$ the untwisted derived Hall product,
which is associative by \cite{Toen,XX}.
For each triangle $X\to M\to Y\to X[1]$, we have
$[M]=[X]+[Y]$ in $K_0(\D)$.
Since $\chi_\D$ is bilinear on $K_0(\D)$,
the twisted product is also associative.

In both algebras, the unit $\one$ is the basis element
corresponding to the zero object.
The algebra $\HA$ is $\Lambda^+$-graded with
$\deg_\Lambda u_X=\dd\,X$.

\subsection{The associated graded algebra}
We define $\lambda(M)=\dim_k H^*(M)$ for $M\in\D$. For a triangle
$X\to M\to Y\xrightarrow{\delta} X[1]$, the long exact cohomology
sequence gives
\[
 \lambda(M)=\lambda(X)+\lambda(Y)-2\dim_k\operatorname{im}H^*(\delta).
\]
Thus $\lambda(M)=\lambda(X)+\lambda(Y)$ precisely when the triangle
induces a short exact sequence
\[
  0\longrightarrow H^*(X)\longrightarrow H^*(M)
   \longrightarrow H^*(Y)\longrightarrow 0.
\]
Let $F_a\HH=0$ for $a<0$ and, for $a\geq0$, let
\[
 F_a\HH=\operatorname{span}_{\K}
       \{[M]\mid\lambda(M)\le a\}.
\]
It follows that $F_a\HH*F_b\HH\subseteq F_{a+b}\HH$. This filtration
is exhaustive since $\lambda(M)$ is finite for all $M$. We define
\[
 \gr_F\HH=\bigoplus_{a\ge0}F_a\HH/F_{a-1}\HH,\qquad
 \sigma_M=[M]+F_{\lambda(M)-1}\HH.
\]
The next proposition determines the coefficients of highest degree.

\begin{proposition}\label{prop:leading}
For $X,Y,M\in\A$ with $\lambda(M)=\lambda(X)+\lambda(Y)$, we have
\begin{equation}\label{eq:leading}
 F_{X,Y}^M=q^{P(X,Y)}g_{X,Y}^M.
\end{equation}
\end{proposition}
\begin{proof}
Let $f\colon X\to M$ be a morphism in $\D$ and let $C_f$
be its cone. Since $\lambda(M)=\lambda(X)+\lambda(Y)$,
it follows from the long exact cohomology sequence and
Lemma~\ref{lem:totalization}(b) that $C_f\cong Y$ if and
only if $H^*(f)$ is a monomorphism in $\A$ with cokernel
isomorphic to $Y$.
By the definition of the ordinary Hall numbers, the number
of such monomorphisms is $g_{X,Y}^M|\Aut_\A(X)|$.
Thus, by Corollary~\ref{cor:automorphism}, we have
\[
 |\Hom_\D(X,M)_Y|
 =
 q^{e_{-1}(X,M)}g_{X,Y}^M|\Aut_\A(X)|.
\]
It now follows from \eqref{eq:toen-euler},
\eqref{eq:derived-automorphism-count} and
\eqref{eq:leading-cancellation} that
\[
 F_{X,Y}^M=q^{P(X,M)-P(X,X)}g_{X,Y}^M.
\]
If $g_{X,Y}^M\ne0$, then $\dd\,M=\dd\,X+
\dd\,Y$, so bilinearity gives $P(X,M)-P(X,X)=P(X,Y)$.
If $g_{X,Y}^M=0$, both sides of \eqref{eq:leading} vanish.
\end{proof}

\subsection{The bilinear form and the twist}

Recall Ringel's construction \cite[Part~II, \S\,1]{RingelGreen}.
Let $B$ be a $\Lambda$-graded algebra and $\varphi$ an integral
bilinear form on $\Lambda$. The algebra $B_{[v,\varphi]}$ has the
same underlying graded vector space as $B$. The product of
$f\in B_x$ and $g\in B_y$ is $v^{\varphi(x,y)}fg$.
Bilinearity gives associativity.

In our case the comparison of the two Hall multiplications gives
\begin{equation}\label{eq:twist-form}
 \varphi(x,y)=2P(x,y)+\chi_\D(y,x)-\chi_0(y,x).
\end{equation}
By Proposition~\ref{prop:graded-euler-forms}, $\varphi$ is an integral
bilinear form on $\Lambda$. The corresponding bicharacter is
\begin{equation}\label{eq:bicharacter}
 \beta(x,y)=v^{\varphi(x,y)}
 =q^{P(x,y)}v^{\chi_\D(y,x)-\chi_0(y,x)}.
\end{equation}
We denote by $\HA^\beta$ the resulting algebra and $*_\beta$ for
its multiplication. Thus $f *_\beta g=\beta(x,y)(f *_0 g)$ for
homogeneous elements of degrees $x$ and $y$.

\begin{theorem}\label{thm:associated-graded-hall}\label{thm:intro-filtration}
The assignment $u_X\mapsto\sigma_X$ induces an isomorphism of graded
algebras
\[
 \Theta\colon\HA^\beta\xrightarrow{\ \sim\ }\gr_F\HH,
 \qquad \deg u_X=\dim_k X .
\]
\end{theorem}

\begin{proof}
By Lemma~\ref{lem:totalization}(b), $\Theta$ takes a homogeneous basis
of $\HA^\beta$ bijectively onto a homogeneous basis of $\gr_F\HH$.
For $x=\dd\,X$ and $y=\dd\,Y$, Proposition~\ref{prop:leading} gives
\[
 \begin{aligned}
 \sigma_X * \sigma_Y
 &=
 v^{\chi_{\D}(Y,X)}
 \sum_{\lambda(M)=\lambda(X)+\lambda(Y)}
 F_{X,Y}^{M}\sigma_M\\
 &=
 q^{P(X,Y)}v^{\chi_{\D}(Y,X)}
 \sum_{[M]}g_{X,Y}^{M}\sigma_M\\
 &=
 \beta(x,y)v^{\chi_0(Y,X)}
 \sum_{[M]}g_{X,Y}^{M}\sigma_M\\
 &=
 \Theta(u_X*_\beta u_Y).
 \end{aligned}
\]
In the second equality we used $g_{X,Y}^M=0$ unless $\dd\,M=x+y$.
\end{proof}

We shall also use the linear isomorphism
\begin{equation}\label{eq:L}
 L\colon\HA\longrightarrow\HH,\qquad u_X\longmapsto[X].
\end{equation}
The map $\Theta$ gives the term of highest degree in a product of
images under $L$. The next corollary bounds the degrees of the
remaining terms.

\begin{corollary}\label{cor:lower-terms}
Let $f,g\in\HA$ be homogeneous elements of degrees
$x,y\in\Lambda^+$, respectively. Then
\[
 L(f)*L(g)-L(f*_\beta g)\in F_{\htg(x)+\htg(y)-2}\HH,
\]
where $F_a\HH=0$ for $a<0$.
\end{corollary}

\begin{proof}
By bilinearity, it suffices to consider the case
$f=u_X$ and $g=u_Y$. Let
$n=\lambda(X)+\lambda(Y)$.
By Proposition~\ref{prop:leading}, we have
\[
\begin{aligned}
 &L(u_X)*L(u_Y)-L(u_X*_\beta u_Y)\\
 &\qquad=
 v^{\chi_\D(Y,X)}
 \sum_{\lambda(M)<n}F_{X,Y}^M[M].
\end{aligned}
\]
For each $M$ occurring in the above sum, there is
a triangle
\[
 X\longrightarrow M\longrightarrow Y
 \xrightarrow{\delta}X[1]
\]
such that $H^*(\delta)\ne0$. Hence
\[
 \lambda(M)
 =n-2\dim_k\operatorname{im}H^*(\delta)
 \leq n-2.
\]
The assertion follows.
\end{proof}

\begin{example}\label{ex:coefficient}
Let $Q=K_{2,2}$ be the graded quiver of Example~\ref{ex:degree-one-arrow}.
Let
\[
 U=S_{Q_1},\qquad V=S_T,\qquad
 X=U\oplus V,\qquad Y=U\langle1\rangle.
\]
Recall that $Y\cong U[1]$ in $\D$.

We first compute the ordinary Hall numbers.
Consider a short exact sequence in $\A$
\[
 0\longrightarrow X\longrightarrow M
 \longrightarrow Y\longrightarrow0.
\]
The representation $M$ is supported at the vertices
\[
 (Q_1,-1),\qquad (Q_1,0),\qquad (T,0),
\]
and is one-dimensional at each vertices.
The full subquiver of $\wtQ$ on these vertices
contains precisely one arrow
\[
 (Q_1,-1)\longrightarrow(T,0).
\]
Thus there are, up to isomorphism, precisely two
possible middle terms
\[
 M_0=X\oplus Y,\qquad M_1=U\oplus E,
\]
where $E$ is the representation on $(Q_1,-1)\to(T,0)$ with
both spaces equal to $k$ and arrow map $1_k$, extended by zero.
It is the middle term of every nonsplit extension of $Y$ by $V$.
In either case, there is a unique subrepresentation
isomorphic to $X$ with quotient isomorphic to $Y$.
Hence
\[
 g_{X,Y}^{M_0}=g_{X,Y}^{M_1}=1.
\]

By \eqref{eq:internal-euler}, we have
\[
 \chi_b(X,Y)=\delta_{b,-1},
 \qquad
 \chi_b(Y,X)=\delta_{b,1}-\delta_{b,0}.
\]
It follows from \eqref{eq:P} and
\eqref{eq:total-euler} that
\[
 P(X,Y)=-1,\qquad
 \chi_0(Y,X)=-1,\qquad
 \chi_\D(Y,X)=-2.
\]
Since
\[
 \lambda(M_0)=\lambda(M_1)
 =\lambda(X)+\lambda(Y)=3,
\]
Proposition~\ref{prop:leading} yields
\[
 F_{X,Y}^{M_0}=F_{X,Y}^{M_1}=q^{-1}.
\]

We next determine the remaining middle terms in
the derived Hall product.
Consider a triangle in $\D$
\[
 X\longrightarrow M\longrightarrow Y
 \xrightarrow{\delta}X[1].
\]
Taking cohomology degree by degree and regarding the terms as
$k^{Q_0}$-modules, we obtain the exact sequence
\[
 0\longrightarrow H^{-1}(M)
 \longrightarrow U
 \xrightarrow{H^{-1}(\delta)}
 U\oplus V
 \longrightarrow H^0(M)
 \longrightarrow0.
\]
If $H^{-1}(\delta)=0$, then
$\lambda(M)=3$, and hence $M$ is isomorphic
to either $M_0$ or $M_1$.
Otherwise, $H^{-1}(\delta)$ is injective with
cokernel isomorphic to $V$.
Thus
\[
 H^{-1}(M)=0,\qquad H^0(M)\cong V,
\]
and Lemma~\ref{lem:totalization}(b) implies that
$M\cong V$.

It remains to compute $F_{X,Y}^{V}$.
By Lemma~\ref{lem:totalization}(c), we have
\[
 \Hom_\D(U,V)\cong k,\qquad
 \Hom_\D(V,U)=0,
\]
and
\[
 \End_\D(U)\cong\End_\D(V)\cong k.
\]
In particular,
\[
 \End_\D(X)\cong
 \begin{pmatrix}
 k&0\\
 k&k
 \end{pmatrix},
 \qquad
 |\Aut_\D(X)|=q(q-1)^2.
\]
A morphism
\[
 f=(f_1,f_2)\colon U\oplus V\longrightarrow V
\]
has cone isomorphic to $Y$ if and only if
$f_2$ is invertible. Indeed, if $f_2$ is invertible,
then $f$ is isomorphic to the canonical projection
$U\oplus V\to V$, whose cone is isomorphic to $U[1]$.
Conversely, if $f_2=0$, then $H^*(f)=0$,
and hence the cone of $f$ cannot be isomorphic to $Y$.
Consequently,
\[
 |\Hom_\D(X,V)_Y|=q(q-1).
\]
Moreover,
\[
 \Hom_\D(X,X[r])=\Hom_\D(X,V[r])=0
 \qquad\text{for all }r<0.
\]
Hence $\{X,X\}=\{X,V\}=1$, and we obtain
\[
 F_{X,Y}^{V}
 =
 \frac{|\Hom_\D(X,V)_Y|}{|\Aut_\D(X)|}
 \frac{\{X,V\}}{\{X,X\}}
 =
 \frac{1}{q-1}.
\]

It follows that the untwisted derived Hall product
is given by
\[
 [X]\cdot[Y]
 =
 q^{-1}([M_0]+[M_1])
 +\frac{1}{q-1}[V].
\]
Since $\chi_\D(Y,X)=-2$, the twisted derived Hall
product is
\[
 [X]*[Y]
 =
 q^{-2}([M_0]+[M_1])
 +\frac{1}{q(q-1)}[V].
\]
As $\lambda(V)=1$, passing to the associated graded
algebra gives
\[
 \sigma_X*\sigma_Y
 =
 q^{-2}(\sigma_{M_0}+\sigma_{M_1}).
\]

Here $\beta(\dd\,X,\dd\,Y)=q^{-1}v^{-1}$ and
$\chi_0(Y,X)=-1$. Thus
\[
 u_X *_\beta u_Y=q^{-2}(u_{M_0}+u_{M_1}),
\]
in agreement with Theorem~\ref{thm:associated-graded-hall}.
\end{example}

\subsection{The skew-symmetric part of the bilinear form}

We denote by $(x,y)_0=\chi_0(x,y)+\chi_0(y,x)$ the symmetrized Euler form
of $\A$. For $x,y\in\Lambda$, recall that $\varphi$ was defined in \eqref{eq:twist-form}, let
\[
 s(x,y)=\frac{\beta(x,y)}{\beta(y,x)},\qquad
 \omega(x,y)=\varphi(x,y)-\varphi(y,x).
\]
The following expression for $s$ will be used both for the Serre
relations and for Green's comultiplication.
\begin{equation}\label{eq:s-shifts}
 s(x,y)=v^{\omega(x,y)},\qquad
 \omega(x,y)=\sum_{b>0}(-1)^b
 \bigl((x,\tau^{-b}y)_0-(x,\tau^b y)_0\bigr).
\end{equation}
Indeed, by \eqref{eq:P} and \eqref{eq:total-euler},
\[
 2P(x,y)-\chi_\D(x,y)+\chi_0(x,y)
 =\sum_{b>0}(-1)^b\bigl(\chi_{-b}(x,y)-\chi_b(x,y)\bigr).
\]
We apply the above formula to $(x,y)$ and $(y,x)$ and
take the difference. Then \eqref{eq:s-shifts} follows
from the identity
\[
 (x,\tau^b y)_0=\chi_b(x,y)+\chi_{-b}(y,x).
\]
For distinct vertices $c,d\in\wtQ_0$, let
\[
 s_{cd}=s(e_c,e_d),\qquad m_{cd}=-(e_c,e_d)_0 .
\]
By \eqref{eq:euler2}, $m_{cd}$ counts all arrows between $c$ and $d$,
in either direction. Since $Q$ has no loops,
$(e_c,e_{\tau^b c})_0=2\delta_{b,0}$. Thus for every $\ell>0$,
\begin{equation}\label{eq:omega-shifts}
 \omega(e_c,e_{\tau^\ell c})=-\omega(e_{\tau^\ell c},e_c)
 =2(-1)^\ell,\qquad s_{c,\tau^\ell c}=q^{(-1)^\ell}.
\end{equation}

The functor $\iota$ sends short exact sequences in $\A$
to triangles in $\D$. It therefore induces a homomorphism
of Grothendieck groups
\[
 \pi\colon K_0(\A)\longrightarrow K_0(\D).
\]
The Euler form $\chi_\D$ is defined on $K_0(\D)$.
The following proposition shows that the bicharacter
$\beta$ in Theorem~\ref{thm:associated-graded-hall}
does not descend to $K_0(\D)$ when $Q_0\ne\varnothing$.

\begin{proposition}\label{prop:bicharacter-K0}
Suppose that $Q_0\ne\varnothing$. Let
\[
 \pi\colon K_0(\A)\longrightarrow K_0(\D)
\]
be the homomorphism of group induced by $\iota$.
Then the bicharacter $\beta$ does not factor through $\pi$.
\end{proposition}

\begin{proof}
Suppose that there is a bicharacter
$\overline\beta\colon K_0(\D)\times K_0(\D)\longrightarrow\K^\times$
such that
\[
 \beta(x,y)=\overline\beta(\pi(x),\pi(y))
 \qquad\text{for all }x,y\in K_0(\A).
\]
Fix $c\in\wtQ_0$ and let $a=\pi(e_c)$.
Since $S_{\tau c}\cong S_c[1]$ in $\D$, we have $\pi(e_{\tau c})=-a$.
It follows that
\[
 \begin{aligned}
 \beta(e_c,e_{\tau c})
 &=\overline\beta(a,-a)
 =\overline\beta(a,a)^{-1}\\
 &=\overline\beta(-a,a)=\beta(e_{\tau c},e_c).
 \end{aligned}
\]
On the other hand, \eqref{eq:s-shifts} and \eqref{eq:omega-shifts} give
\[
 \frac{\beta(e_c,e_{\tau c})}{\beta(e_{\tau c},e_c)}
 =q^{-1}\ne1,
\]
a contradiction.
\end{proof}

\section{The shifts of the simple modules}\label{sec:serre}

For $c=(i,p)$ we have $S_c\cong S_i[-p]$ in $\D$.
Let $\CD$ be the subalgebra of $\HH$ generated by the elements
$z_c=[S_c]$, $c\in\wtQ_0$. We first give a presentation of $\CD$.
We then determine when $\CD=\HH$. In $\HH$, we write $fg$ for $f*g$.

We use the symmetric quantum integers and quantum binomial
coefficients. For $n\geq1$, let
\[
 [n]_v=\frac{v^n-v^{-n}}{v-v^{-1}},\qquad
 [n]_v!=\prod_{a=1}^n[a]_v,\qquad
 [0]_v!=1.
\]
For $0\leq j\leq n$, let
\[
 \qbin{n}{j}=\frac{[n]_v!}{[j]_v![n-j]_v!}.
\]

\subsection{The twisted composition algebra}

Let $\CA$ be the composition algebra of $\A$. It is the subalgebra
of $\HA$ generated by the elements $E_c=u_{S_c}$, $c\in\wtQ_0$.
We first apply the twist of \eqref{eq:bicharacter} to the
Ringel--Green presentation.

\begin{lemma}\label{lem:twisted-serre}
The algebra $\CA^\beta$ is generated by the $E_c$, $c\in\wtQ_0$,
subject to the relations
\begin{equation}\label{eq:graded-serre}
 \sum_{j=0}^{N}(-s_{cd})^j\qbin{N}{j} E_c^{N-j}E_dE_c^j=0,
 \qquad c\ne d,\quad N=1+m_{cd}.
\end{equation}
Here the products are taken with respect to $*_\beta$.
\end{lemma}

\begin{proof}
For a finite set $I\subset\wtQ_0$, let $Q_I$ be the full subquiver on $I$.
we identify $\rep_k(Q_I)$ with the full subcategory
of $\A$ consisting of representations supported on $I$.
It is closed under subobjects, quotients and extensions. Thus the Hall
numbers and the Euler form of $Q_I$ agree with those computed in $\A$.
By the Ringel--Green theorem \cite{Green,Ringel}
(see also \cite[Theorem~3.16]{Sch}), the composition algebra of $Q_I$
is generated by the $E_c$, $c\in I$, subject to the relations
\[
 \sum_{j=0}^{N}(-1)^j
 \qbin{N}{j}E_c^{N-j}E_dE_c^j=0,
 \qquad c,d\in I,\quad c\ne d,
\]
where $N=1+m_{cd}$ and the multiplication is given
by $*_0$.
Since each relation among the generators of $\CA$
involves only finitely many vertices of $\wtQ$,
the same presentation holds for $\CA$.

For homogeneous elements $f_1,\ldots,f_l$ of degrees $x_1,\ldots,x_l$,
the formula of \cite[Part~II, \S\,1]{RingelGreen} can be written as
\begin{equation}\label{eq:word-twist}
 f_1 *_\beta\cdots *_\beta f_l
 =
 \left(\prod_{1\leq a<b\leq l}\beta(x_a,x_b)\right)
 f_1 *_0\cdots *_0 f_l.
\end{equation}
Indeed, each multiplication introduces one factor
$\beta(x_a,x_b)$ for each pair $(a,b)$.

For $0\leq j\leq N$, let $w_j$ and $w_j^\beta$ denote
the products $E_c^{N-j}E_dE_c^j$ with respect to
$*_0$ and $*_\beta$, respectively.
By \eqref{eq:word-twist}, we have
\[
 \begin{aligned}
 w_j^\beta
 &=
 \beta(e_c,e_c)^{\binom{N}{2}}
 \beta(e_c,e_d)^{N-j}
 \beta(e_d,e_c)^j w_j\\
 &=
 \beta(e_c,e_c)^{\binom{N}{2}}
 \beta(e_c,e_d)^N s_{cd}^{-j}w_j.
 \end{aligned}
\]
It follows that
\[
 \sum_{j=0}^N(-s_{cd})^j\qbin{N}{j}w_j^\beta
 =\beta(e_c,e_c)^{\binom N2}\beta(e_c,e_d)^N
 \sum_{j=0}^N(-1)^j\qbin{N}{j}w_j=0.
\]
Thus the elements $E_c$ satisfy \eqref{eq:graded-serre}.

Let $B$ be the algebra with generators $b_c$ and relations
\eqref{eq:graded-serre}, with $E_c$ replaced by $b_c$.
Each relation is homogeneous of degree $Ne_c+e_d$. Hence
$\deg_\Lambda b_c=e_c$ defines a grading of $B$.
Twisting the surjection $B\to\CA^\beta$ by $\beta^{-1}$ gives
a surjection $B^{\beta^{-1}}\to\CA$. The same calculation with
$\beta^{-1}$ shows that the $b_c$ satisfy the quantum Serre
relations in $B^{\beta^{-1}}$. The assignment $E_c\mapsto b_c$
therefore gives an inverse. It follows that $B\simeq\CA^\beta$.
\end{proof}

\subsection{Relations in the derived Hall algebra}

For a subset $I\subseteq\wtQ_0$, let $\A_I$ be the full subcategory
of $\A$ formed by the representations supported on $I$.
We denote by $\Lambda_I=\bigoplus_{c\in I}\Z e_c$ and let $\beta_I$ be the
restriction of $\beta$ to $\Lambda_I\times\Lambda_I$.
Since $\A_I$ is closed under extensions, we may regard
\[
 \HH_{\tw}(\A_I)^{\beta_I}
 =\bigoplus_{[X]\in\Iso(\A_I)}\K u_X
\]
as a subalgebra of $\HA^\beta$.

\begin{lemma}\label{lem:disjoint}
If $I\cap\tau I=\varnothing$, the restriction of $L$ is an injective
algebra homomorphism
\[
 L_I\colon\HH_{\tw}(\A_I)^{\beta_I}\longrightarrow\HH,
 \qquad u_X\longmapsto[X].
\]
\end{lemma}
\begin{proof}
Let $X,Y\in\A_I$ and consider a triangle
\[
 \iota X\longrightarrow M\longrightarrow \iota Y
 \xrightarrow{\delta}(\iota X)[1].
\]
The supports of $Y$ and $\tau X$ are contained in $I$ and $\tau I$,
respectively. They are disjoint, so every component of a morphism
$Y\to\tau X$ in $\A$ is zero. In particular,
$H^*(\delta)\in\Hom_\A(Y,\tau X)$ vanishes. Since $H^*(\iota X)=X$
and $H^*(\iota Y)=Y$, the long exact cohomology sequence gives
\[
 0\longrightarrow X\longrightarrow H^*(M)
 \longrightarrow Y\longrightarrow0.
\]
Thus $H^*(M)$ belongs to $\A_I$ and
\[
 \lambda(M)=\lambda(X)+\lambda(Y).
\]
By Proposition~\ref{prop:leading}, we obtain
\[
 \begin{aligned}
 [X]*[Y]&=L_I(u_X)*L_I(u_Y)\\
 &=v^{\chi_\D(Y,X)}
   \sum_{[M]}F_{X,Y}^M[M]\\
 &=q^{P(X,Y)}v^{\chi_\D(Y,X)}
   \sum_{[M]}g_{X,Y}^M[M]\\
 &=L_I(u_X*_\beta u_Y).
 \end{aligned}
\]
Since $L$ is a linear isomorphism, its restriction
$L_I$ is injective.
\end{proof}

\begin{proposition}\label{prop:lifted}\label{thm:intro-serre}
For each pair $c\ne d$, let $N=1+m_{cd}$.
The algebra $\CD$ is generated by the $z_c$, $c\in\wtQ_0$,
subject to the relations
\begin{equation}\label{eq:derived-serre}
 \sum_{j=0}^{N}(-s_{cd})^j\qbin{N}{j}
 z_c^{N-j}z_d z_c^j
 =
 \frac{v^{-1}}{q-1}
 \bigl(\delta_{d,\tau c}-s_{cd}\delta_{c,\tau d}\bigr)\one .
\end{equation}
Moreover, $\Theta$ restricts
to an isomorphism
\[
 \CA^\beta\xrightarrow{\ \sim\ }\gr_F\CD,
 \qquad F_a\CD=\CD\cap F_a\HH .
\]
\end{proposition}

\begin{proof}
Suppose first that $d\ne\tau c$ and $c\ne\tau d$.
Since $\tau$ has no fixed points, $I=\{c,d\}$ satisfies
$I\cap\tau I=\varnothing$. By Lemma~\ref{lem:disjoint}, we can
apply $L_I$ to \eqref{eq:graded-serre}. This gives
\[
 \sum_{j=0}^{N}(-s_{cd})^j
 \qbin{N}{j}z_c^{N-j}z_dz_c^j=0.
\]
As $\delta_{d,\tau c}=\delta_{c,\tau d}=0$,
this proves \eqref{eq:derived-serre} in this case.

Suppose next that $d=\tau c$. Then $S_d\cong S_c[1]$ in $\D$.
Since $Q$ has no loops, $m_{cd}=0$ and
$\chi_b(S_d,S_c)=\delta_{b,1}$. Thus $\chi_\D(S_d,S_c)=-1$.
By \eqref{eq:omega-shifts}, $s_{cd}=q^{-1}$.

By Lemma~\ref{lem:totalization}(c), we have
\[
 \Hom_\D(S_c,S_c[r])\cong
 \begin{cases}
 k&\text{if }r=0,\\
 0&\text{otherwise}.
 \end{cases}
\]
Consider a triangle
\[
 S_c\longrightarrow M\longrightarrow S_d
 \xrightarrow{\delta}S_c[1].
\]
Since $S_d\cong S_c[1]$ and $\End_\D(S_c[1])\cong k$,
the morphism $\delta$ is either zero or an isomorphism.
In the former case, the triangle splits and
$M\cong S_c\oplus S_d$. In the latter case,
we have $M\cong0$.

On the other hand, since
\[
 \Hom_\D(S_c,S_d[1])
 \cong\Hom_\D(S_c,S_c[2])=0,
\]
every triangle of the form
\[
 S_d\longrightarrow M\longrightarrow S_c
 \longrightarrow S_d[1]
\]
splits. Thus the only possible middle terms in the
product $z_cz_d$ are $S_c\oplus S_d$ and $0$, whereas
the only middle term in the product $z_dz_c$ is
$S_c\oplus S_d$.

Since $m_{cd}=0$, it follows from
Lemma~\ref{lem:twisted-serre} that
\[
 E_cE_d-q^{-1}E_dE_c=0.
\]
Applying the isomorphism $\Theta$ in
Theorem~\ref{thm:associated-graded-hall}, we obtain
\[
 \sigma_{S_c}\sigma_{S_d}
 -q^{-1}\sigma_{S_d}\sigma_{S_c}=0.
\]
By the definition of the multiplication in $\gr_F\HH$,
this implies that
\[
 z_cz_d-q^{-1}z_dz_c\in F_1\HH.
\]
Since $\lambda(S_c\oplus S_d)=2$, it follows from the
definition of $F_1\HH$ and the linear independence of
the basis elements $[M]$ of $\HH$ that the coefficient
of $[S_c\oplus S_d]$ in $z_cz_d-q^{-1}z_dz_c$ is zero.
Consequently,
\[
 z_cz_d-q^{-1}z_dz_c
 =v^{\chi_\D(S_d,S_c)}F_{S_c,S_d}^{0}\one.
\]

It remains to compute $F_{S_c,S_d}^{0}$.
Since the unique morphism from $S_c$ to $0$ has cone
isomorphic to $S_c[1]\cong S_d$, we have
\[
 |\Hom_\D(S_c,0)_{S_d}|=1.
\]
Moreover,
\[
 |\Aut_\D(S_c)|=q-1,\qquad
 \{S_c,0\}=\{S_c,S_c\}=1.
\]
By \eqref{eq:toen-euler}, we obtain
\[
 F_{S_c,S_d}^{0}
 =
 \frac{|\Hom_\D(S_c,0)_{S_d}|}{|\Aut_\D(S_c)|}
 \frac{\{S_c,0\}}{\{S_c,S_c\}}
 =\frac{1}{q-1}.
\]
Since $\chi_\D(S_d,S_c)=-1$, we deduce that
\begin{equation}\label{eq:adjacent}
 z_cz_{\tau c}-q^{-1}z_{\tau c}z_c
 =\frac{v^{-1}}{q-1}\one.
\end{equation}

Finally, suppose that $c=\tau d$. Then
$s_{cd}=s_{dc}^{-1}=q$. Interchanging $c$ and $d$
in \eqref{eq:adjacent}, we obtain
\[
 z_dz_c-q^{-1}z_cz_d
 =\frac{v^{-1}}{q-1}\one,
\]
or equivalently,
\[
 z_cz_d-qz_dz_c=-\frac{v}{q-1}\one.
\]
This proves \eqref{eq:derived-serre} in all cases.

It remains to show that these relations suffice.
Let $R$ be the algebra given by generators $t_c$, $c\in\wtQ_0$,
and relations \eqref{eq:derived-serre}, with $z_c$ replaced by $t_c$.
By the above calculation, the assignment
$t_c\mapsto z_c$ induces a surjective algebra
homomorphism
\[
 \xi\colon R\longrightarrow\CD.
\]

For $a\geq0$, let
\[
 W_aR=
 \operatorname{span}_{\K}
 \{t_{c_1}\cdots t_{c_l}
 \mid 0\leq l\leq a,\ c_i\in\wtQ_0\}
\]
and let $W_{-1}R=0$.
This defines an exhaustive multiplicative filtration
of $R$. Since $z_c\in F_1\HH$ for all $c\in\wtQ_0$,
we have
\[
 \xi(W_aR)\subseteq F_a\HH.
\]
Thus $\xi$ induces a homomorphism of graded algebras
\[
 \gr\xi\colon\gr_W R\longrightarrow\gr_F\HH.
\]

Let $\overline{t}_c$ denote the image of $t_c$
in $W_1R/W_0R$.
Taking the images of both sides of
\eqref{eq:derived-serre} in $W_{N+1}R/W_NR$,
we obtain
\[
 \sum_{j=0}^{N}(-s_{cd})^j
 \qbin{N}{j}
 \overline{t}_c^{N-j}\overline{t}_d
 \overline{t}_c^j=0.
\]
It follows from Lemma~\ref{lem:twisted-serre}
that the assignment $E_c\mapsto\overline{t}_c$
induces a surjective homomorphism of graded algebras
\[
 \psi\colon\CA^\beta\longrightarrow\gr_W R.
\]
We thus have homomorphisms of graded algebras
\[
 \CA^\beta
 \xrightarrow{\psi}
 \gr_W R
 \xrightarrow{\gr\xi}
 \gr_F\HH.
\]
Since
\[
 (\gr\xi\circ\psi)(E_c)
 =\sigma_{S_c}=\Theta(E_c)
\]
for all $c\in\wtQ_0$, the composition
$\gr\xi\circ\psi$ is the restriction of $\Theta$
to $\CA^\beta$. In particular, it is injective.
Since $\psi$ is surjective, it follows that
$\psi$ is an isomorphism and $\gr\xi$ is injective.

Now let $f$ be a nonzero element of $R$ and let $a$
be the least nonnegative integer such that $f\in W_aR$.
Then
\[
 f+W_{a-1}R\ne0.
\]
By the injectivity of $\gr\xi$, we have
\[
 \xi(f)+F_{a-1}\HH
 =(\gr\xi)(f+W_{a-1}R)\ne0.
\]
In particular, $\xi(f)\ne0$.
Thus $\xi$ is injective and hence an isomorphism.

Moreover, the above argument shows that
\[
 \xi(f)\in F_a\HH\setminus F_{a-1}\HH
 \quad\text{whenever}\quad
 f\in W_aR\setminus W_{a-1}R.
\]
It follows that
\[
 \xi(W_aR)=\CD\cap F_a\HH
\]
for all $a\geq0$. Consequently, $\Theta$ restricts
to an isomorphism of graded algebras
\[
 \CA^\beta\xrightarrow{\ \sim\ }\gr_F\CD.
\]
\end{proof}

\subsection{The usual quantum Serre relations}

For two lifts of the same vertex, $\omega$ is given by
\eqref{eq:omega-shifts} and skew-symmetry. If $c=(i,p)$ and $d=(j,r)$
with $i\ne j$, then $(e_c,e_{\tau^b d})_0=-m_{c,\tau^b d}$ for all
$b\in\Z$. Thus \eqref{eq:s-shifts} gives
\begin{equation}\label{eq:omega-arrows}
 \omega(e_c,e_d)
 =
 \sum_{b>0}(-1)^b
 \bigl(m_{c,\tau^b d}-m_{c,\tau^{-b}d}\bigr).
\end{equation}
In particular, if $Q$ has no multiple arrows and
$c,d$ are adjacent vertices of $\wtQ$, then
$m_{c,\tau^b d}=0$ for all $b\ne0$, and hence
$\omega(e_c,e_d)=0$.

\begin{corollary}\label{cor:usual-serre}
Let $c,d$ be distinct vertices of $\wtQ$ and let
$N=1+m_{cd}$. Then the quantum Serre relation
\begin{equation}\label{eq:usual-serre}
 \sum_{j=0}^{N}(-1)^j\qbin{N}{j}
 z_c^{N-j}z_dz_c^j=0
\end{equation}
holds in $\HH$ if and only if $\omega(e_c,e_d)=0$.

In particular, if $Q$ has no multiple arrows, then
for any two adjacent vertices $c,d$ of $\wtQ$, we have
\[
 \begin{aligned}
 z_c^2z_d-(v+v^{-1})z_cz_dz_c+z_dz_c^2&=0,\\
 z_d^2z_c-(v+v^{-1})z_dz_cz_d+z_cz_d^2&=0.
 \end{aligned}
\]
\end{corollary}

\begin{proof}
Suppose that $\omega(e_c,e_d)=0$. Then $s_{cd}=1$.
By \eqref{eq:omega-shifts}, we have $d\ne\tau c$
and $c\ne\tau d$. Hence \eqref{eq:usual-serre}
follows from \eqref{eq:derived-serre}.

Conversely, suppose that \eqref{eq:usual-serre} holds.
Taking the image of this relation in
$F_{N+1}\HH/F_N\HH$, we obtain
\[
 \sum_{j=0}^{N}(-1)^j\qbin{N}{j}
 \sigma_{S_c}^{N-j}\sigma_{S_d}\sigma_{S_c}^j=0.
\]
It follows from Theorem~\ref{thm:associated-graded-hall}
that
\begin{equation}\label{eq:ordinary-serre-lift}
 \sum_{j=0}^{N}(-1)^j\qbin{N}{j}
 E_c^{N-j}E_dE_c^j=0
\end{equation}
in $\CA^\beta$.

We claim that the space of relations of degree
$Ne_c+e_d$ among the generators of $\CA^\beta$
is one-dimensional.

Indeed, by Lemma~\ref{lem:twisted-serre}, all the
relations among the generators of $\CA^\beta$ are
generated by \eqref{eq:graded-serre}.
Among these relations, only those corresponding to
$(c,d)$ and $(d,c)$ involve $E_c$ and $E_d$ alone.
They are homogeneous of degrees $Ne_c+e_d$ and
$e_c+Ne_d$, respectively.

Since both relations have total degree $N+1$,
multiplying either of them on the left or on the
right by a monomial of positive degree yields a
relation of total degree greater than $N+1$.
If $N>1$, only the relation corresponding to
$(c,d)$ has degree $Ne_c+e_d$.
If $N=1$, then $
s_{dc}=s_{cd}^{-1}$ and
\[
 E_dE_c-s_{dc}E_cE_d
 =-s_{cd}^{-1}(E_cE_d-s_{cd}E_dE_c).
\]
This proves the claim.

Consequently, there exists $\mu\in\K$ such that
\[
 (-1)^j\qbin{N}{j}
 =\mu(-s_{cd})^j\qbin{N}{j}
 \qquad\text{for all }0\leq j\leq N.
\]
Taking $j=0$ and $j=1$, we obtain
\[
 \mu=1,\qquad [N]_v=s_{cd}[N]_v.
\]
Since $[N]_v\ne0$, we have $s_{cd}=1$.
Hence $\omega(e_c,e_d)=0$.
\end{proof}

\begin{example}\label{ex:serre-k22}
Consider the graded quiver $K_{2,2}$ in
Example~\ref{ex:degree-one-arrow}. Let
\[
 a=(Q_1,0),\qquad c=(Q_1,-1),\qquad d=(T,0).
\]
Thus $c=\tau a$. In Example~\ref{ex:coefficient} we have
$U=S_a$, $Y=S_c$ and $V=S_d$. The full subquiver on these vertices is
\[
 \begin{tikzcd}
  a && c\arrow[r] & d .
 \end{tikzcd}
\]
Since the arrow $Q_1\to T$ has degree one,
the covering quiver $\wtQ$ contains the arrows
\[
 (Q_1,0)\longrightarrow(T,1),
 \qquad
 (Q_1,-1)\longrightarrow(T,0).
\]
It follows that
\[
 m_{a,\tau^b d}=\delta_{b,-1},
 \qquad
 m_{c,\tau^b d}=\delta_{b,0}
 \qquad\text{for all }b\in\Z.
\]
Equations \eqref{eq:omega-shifts} and \eqref{eq:omega-arrows} give
\[
 \begin{array}{c|rrr}
  (x,y)&(a,d)&(c,d)&(a,c)\\ \hline
  m_{xy}&0&1&0\\
  \omega(e_x,e_y)&1&0&-2\\
  s_{xy}&v&1&q^{-1}
 \end{array}
\]
Since $m_{ad}=m_{ac}=0$, it follows from
Proposition~\ref{prop:lifted} that
\[
 z_az_d=vz_dz_a,\qquad
 z_az_c-q^{-1}z_cz_a=\frac{v^{-1}}{q-1}\one.
\]
For the pair $(a,c)$ the two products are
\[
 \begin{aligned}
 z_az_c
 &=q^{-1}v^{-1}[S_a\oplus S_c]
   +\frac{v^{-1}}{q-1}\one,\\
 z_cz_a
 &=v^{-1}[S_a\oplus S_c].
 \end{aligned}
\]
The constant term vanishes in $F_2\HH/F_1\HH$. Hence
$\sigma_{S_a}\sigma_{S_c}=q^{-1}\sigma_{S_c}\sigma_{S_a}$.
For $c,d$ we have $m_{cd}=1$ and $s_{cd}=1$. Hence
\[
 \begin{aligned}
 z_c^2z_d-(v+v^{-1})z_cz_dz_c+z_dz_c^2&=0,\\
 z_d^2z_c-(v+v^{-1})z_dz_cz_d+z_cz_d^2&=0.
 \end{aligned}
\]
\end{example}

\begin{example}\label{ex:parallel}
Let $Q$ be the Kronecker quiver
\[
 \begin{tikzcd}
 i\arrow[r,shift left,"\alpha"]
  \arrow[r,shift right,"\gamma"']
 &j
 \end{tikzcd}
\]
with $\deg\alpha=0$ and $\deg\gamma=1$.
Thus the arrows of $\wtQ$ are given by
\[
 (i,p)\longrightarrow(j,p),
 \qquad
 (i,p)\longrightarrow(j,p+1),
 \qquad p\in\Z.
\]
In particular, $\wtQ$ has no multiple arrows.

Let $c=(i,0)$ and $d=(j,0)$. Then
\[
 m_{c,\tau^b d}
 =\delta_{b,0}+\delta_{b,-1}
 \qquad\text{for all }b\in\Z.
\]
By \eqref{eq:omega-arrows}, we have
\[
 \omega(e_c,e_d)=1.
\]
Hence $m_{cd}=1$, $s_{cd}=v$ and $s_{dc}=v^{-1}$.
It follows from Proposition~\ref{prop:lifted} that
\[
 \begin{aligned}
 z_c^2z_d-(q+1)z_cz_dz_c+qz_dz_c^2&=0,\\
 z_d^2z_c-(q^{-1}+1)z_dz_cz_d+q^{-1}z_cz_d^2&=0.
 \end{aligned}
\]
By Corollary~\ref{cor:usual-serre}, the elements
$z_c$ and $z_d$ do not satisfy the usual quantum
Serre relations.

Thus, in the second assertion of
Corollary~\ref{cor:usual-serre}, the assumption that
$Q$ has no multiple arrows cannot be replaced by
the assumption that $\wtQ$ has no multiple arrows.
\end{example}

\begin{example}\label{ex:three-arrows}
Let $Q$ be the generalized Kronecker quiver with
two vertices $i,j$ and three arrows
$\alpha,\beta,\gamma\colon i\to j$.
We consider two different gradings on $Q$.
In both cases, let $c=(i,0)$ and $d=(j,0)$.

\smallskip
\noindent
(a) Suppose that
\[
 \deg\alpha=0,\qquad
 \deg\beta=1,\qquad
 \deg\gamma=2.
\]
Then the arrows in $\wtQ$ starting at $c$ are
\[
 (i,0)\longrightarrow(j,0),\qquad
 (i,0)\longrightarrow(j,1),\qquad
 (i,0)\longrightarrow(j,2).
\]
Thus
\[
 m_{c,\tau^b d}
 =\delta_{b,0}+\delta_{b,-1}+\delta_{b,-2}.
\]
It follows from \eqref{eq:omega-arrows} that
\[
 \omega(e_c,e_d)=1-1=0.
\]
Since $m_{cd}=1$, we obtain
\[
 \begin{aligned}
 z_c^2z_d-(v+v^{-1})z_cz_dz_c+z_dz_c^2&=0,\\
 z_d^2z_c-(v+v^{-1})z_dz_cz_d+z_cz_d^2&=0.
 \end{aligned}
\]

\smallskip
\noindent
(b) Suppose now that
\[
 \deg\alpha=0,\qquad
 \deg\beta=1,\qquad
 \deg\gamma=3.
\]
In this case, we have
\[
 m_{c,\tau^b d}
 =\delta_{b,0}+\delta_{b,-1}+\delta_{b,-3}.
\]
Hence
\[
 \omega(e_c,e_d)=1+1=2.
\]
Thus $s_{cd}=q$ and $s_{dc}=q^{-1}$.
By Proposition~\ref{prop:lifted}, we have
\[
 \begin{aligned}
 z_c^2z_d-q(v+v^{-1})z_cz_dz_c
 +q^2z_dz_c^2&=0,\\
 z_d^2z_c-q^{-1}(v+v^{-1})z_dz_cz_d
 +q^{-2}z_cz_d^2&=0.
 \end{aligned}
\]

In both cases, the full subquiver of $\wtQ$ on
the vertices $c$ and $d$ is of type $A_2$.
However, by Corollary~\ref{cor:usual-serre},
the elements $z_c$ and $z_d$ satisfy the usual
quantum Serre relations only in case~(a).
\end{example}

\subsection{Generation by shifts of simple modules}

We call a quiver \emph{locally Dynkin} if each of its finite full
subquivers is a disjoint union of Dynkin quivers.

\begin{proposition}\label{prop:full}
We have $\CD=\HH$ if and only if $\wtQ$ is locally
Dynkin.
\end{proposition}

\begin{proof}
By Theorem~\ref{thm:associated-graded-hall} and Proposition~\ref{prop:lifted},
$\Theta$ identifies $\CA^\beta\subseteq\HA^\beta$ with
$\gr_F\CD\subseteq\gr_F\HH$. Thus $\CD=\HH$ implies $\CA=\HA$.

Conversely, if $\CA=\HA$, then $\gr_F\CD=\gr_F\HH$.
For $x\in F_a\HH$ choose $y\in F_a\CD$ with
$x-y\in F_{a-1}\HH$. Induction on $a$, starting with
$F_{-1}\HH=0$, gives $x\in\CD$. This proves $\CD=\HH$.

It remains to determine when $\CA=\HA$.
Let $I$ be a finite subset of $\wtQ_0$ and let $Q_I$
be the full subquiver of $\wtQ$ with vertex set $I$.
Recall that
\[
 \A_I=\{X\in\A\mid\supp X\subseteq I\}
 \simeq\rep_k(Q_I).
\]
We claim that
\begin{equation}\label{eq:composition-intersection}
 \HH_{\tw}(\A_I)\cap\CA
 =\mathcal C_{\tw}(\A_I).
\end{equation}
Indeed, the inclusion from right to left is clear.
For the converse, observe that $\CA$ is graded by
$\Lambda^+$ and that the monomial
\[
 E_{c_1}*_0\cdots *_0E_{c_l}
\]
is homogeneous of degree
$e_{c_1}+\cdots+e_{c_l}$.
If this dimension vector is supported on $I$, then
$c_1,\ldots,c_l\in I$.
Since $\CA$ is spanned by such monomials, the reverse
inclusion follows.

Suppose that $\CA=\HA$. By
\eqref{eq:composition-intersection}, we have
\[
 \mathcal C_{\tw}(\A_I)=\HH_{\tw}(\A_I)
\]
for every finite subset $I$ of $\wtQ_0$.
By the Ringel--Green theorem
\cite[Theorem~3.16 and Remarks~3.17(ii)]{Sch},
each connected component of $Q_I$ is of Dynkin type.
Thus $\wtQ$ is locally Dynkin.

Conversely, suppose that $\wtQ$ is locally Dynkin.
Let $X\in\A$ and let $I=\supp X$.
Since $X$ is finite-dimensional, $I$ is finite.
By assumption, each connected component of $Q_I$
is of Dynkin type. Applying the Ringel--Green theorem
again, we obtain
\[
 u_X\in\HH_{\tw}(\A_I)
 =\mathcal C_{\tw}(\A_I)
 \subseteq\CA.
\]
Since the elements $u_X$, $[X]\in\Iso(\A)$,
form a basis of $\HA$, we conclude that $\CA=\HA$.
\end{proof}

We now express this criterion in terms of $Q$ and the degrees of
its arrows.
Let $\Gamma$ and $\widetilde\Gamma$ denote the underlying
graphs of $Q$ and $\wtQ$, respectively.
Here the underlying graph of a quiver is obtained by
forgetting the orientation of each arrow. In particular,
two distinct parallel arrows form a cycle of length two
in the underlying graph.

Let $C$ be a cycle in $\Gamma$ and fix an orientation
of $C$. For each arrow $\alpha$ on $C$, let
$\epsilon_\alpha=1$ if the orientation of $\alpha$
agrees with that of $C$ and $\epsilon_\alpha=-1$
otherwise. Let
\[
 d(C)=\sum_{\alpha\in C}\epsilon_\alpha a_\alpha.
\]
Reversing the orientation of $C$ changes the sign
of $d(C)$. In particular, $|d(C)|$ is independent
of the choice of orientation.

Observe that the lift of $C$ to $\widetilde\Gamma$
starting at $(i,p)$ ends at $(i,p+d(C))$.
Indeed, each arrow $\alpha$ contributes $a_\alpha$
or $-a_\alpha$ to the second coordinate according
as its orientation agrees with that of $C$ or not.

\begin{example}\label{ex:kronecker-cycle}
Let $Q$ be the Kronecker quiver with two arrows
\[
 \begin{tikzcd}
 i\arrow[r,shift left,"\alpha"]
  \arrow[r,shift right,"\beta"']
 &j.
 \end{tikzcd}
\]
The underlying graph of $Q$ is a cycle $C$ of
length two. Choosing the orientation of $C$ which
agrees with that of $\alpha$, we obtain
\[
 d(C)=a_\alpha-a_\beta.
\]
Indeed, the lift of $C$ starting at $(i,p)$ is
given by
\[
 (i,p)
 \xrightarrow{(\alpha,p)}
 (j,p+a_\alpha)
 \xleftarrow{(\beta,p+a_\alpha-a_\beta)}
 (i,p+a_\alpha-a_\beta).
\]
In particular, this lift is a cycle if and only if
$a_\alpha=a_\beta$.
\end{example}

The next theorem characterizes the connected graded quivers whose
covering quivers are locally Dynkin.

\begin{theorem}\label{thm:graph}
Let $Q$ be a finite connected acyclic graded quiver.
Then the following conditions are equivalent.
\begin{enumerate}
\item[(i)] $\CD=\HH$.
\item[(ii)] The graded covering quiver $\wtQ$ is
locally Dynkin.
\item[(iii)] The underlying graph of $Q$ is either
a Dynkin diagram or a cycle $C$ with $d(C)\ne0$.
\end{enumerate}
Moreover, if the underlying graph of $Q$ is a Dynkin
diagram, then each connected component of $\wtQ$ is
isomorphic to $Q$. If the underlying graph of $Q$ is
a cycle $C$ with $d(C)\ne0$, then the underlying graph
of $\wtQ$ is a disjoint union of $|d(C)|$ doubly
infinite paths.
\end{theorem}

\begin{proof}
Proposition~\ref{prop:full} gives the equivalence of \textup{(i)}
and \textup{(ii)}. We prove that \textup{(ii)} and \textup{(iii)}
are equivalent.

Suppose first that $\Gamma$ is a tree.
Fix $i\in Q_0$ and choose a lift $(i,p)$ of $i$.
For each $j\in Q_0$, the unique simple path in
$\Gamma$ from $i$ to $j$ lifts uniquely to a path
in $\widetilde\Gamma$ starting at $(i,p)$.
Every walk from $i$ to $j$ in a tree reduces to this simple path
by deleting pairs of consecutive traversals of an edge in opposite
directions. Each deletion leaves the endpoint of the lift unchanged.
Thus, for each vertex $j$ of $Q$, there is a unique
integer $r$ such that $(j,r)$ belongs to the connected
component of $\wtQ$ containing $(i,p)$.
It follows that the covering map
\[
 \wtQ\longrightarrow Q,\qquad (j,r)\longmapsto j,
\]
induces an isomorphism from each connected component
of $\wtQ$ onto $Q$.
Since $Q$ is finite, $\wtQ$ is locally Dynkin if
and only if $Q$ is a Dynkin quiver.

Suppose now that $\Gamma$ contains a cycle $C$.
Choose an orientation of $C$ and label its vertices
$i_0,i_1,\ldots,i_{\ell-1},i_\ell=i_0$ in the order determined
by this orientation.
For $1\leq t\leq\ell$, let $\alpha_t$ be the arrow
of $Q$ corresponding to the $t$-th edge of $C$.
Let
\[
 b_0=0,\qquad
 b_t=\sum_{s=1}^t\epsilon_{\alpha_s}a_{\alpha_s}
 \quad(1\leq t\leq\ell).
\]
Thus $b_\ell=d(C)$.
By the definition of $\wtQ$, the lift of $C$
starting at $(i_0,p)$ has vertex sequence
\[
 (i_0,p),\ (i_1,p+b_1),\ \ldots,\
 (i_{\ell-1},p+b_{\ell-1}),\ (i_0,p+d(C)).
\]
If $d(C)=0$, then this lift is a cycle in
$\widetilde\Gamma$.
Consequently, the full subquiver of $\wtQ$ on
these vertices is not a Dynkin quiver.
Hence $\wtQ$ is not locally Dynkin.

Assume henceforth that $d(C)\ne0$.
For each $n\in\Z$, the lift of $C$ starting at
$(i_0,p+nd(C))$ ends at $(i_0,p+(n+1)d(C))$.
Thus these lifts form a doubly infinite path in
$\widetilde\Gamma$ with vertex set
\[
 I_p=
 \left\{
 (i_t,p+nd(C)+b_t)
 \ \middle|\
 n\in\Z,\ 0\leq t<\ell
 \right\}.
\]
Indeed, suppose that
\[
 (i_t,p+nd(C)+b_t)=(i_s,p+md(C)+b_s).
\]
Since $i_0,\ldots,i_{\ell-1}$ are pairwise distinct,
we have $t=s$. Comparing the second coordinates,
we obtain
\[
 (n-m)d(C)=0.
\]
Since $d(C)\ne0$, we have $n=m$.
Thus all the vertices on this path are distinct.

If $\Gamma=C$, every vertex of $\widetilde\Gamma$ has valency two.
Both edges at a vertex of the path already lie on it.
Hence the path is a connected component.

Let $D=|d(C)|$. For each vertex $(i_t,s)$ there is a unique
$r\in\{0,\ldots,D-1\}$ such that $s-b_t\equiv r\pmod D$.
Writing $s-b_t=r+nd(C)$ gives $(i_t,s)\in I_r$.
The uniqueness of $r$ shows that $I_0,\ldots,I_{D-1}$ are disjoint.
They are therefore the vertex sets of the $D$ connected components.
Every finite full subquiver is a disjoint union of quivers of type $A$,
so $\wtQ$ is locally Dynkin.

Finally, suppose that $\Gamma\ne C$.
Since $\Gamma$ is connected, there is an edge of
$\Gamma$ which does not belong to $C$ and has an
endpoint $i_t$ on $C$.
The vertex $i_t$ is therefore of valency at least
three in $\Gamma$.

By the definition of the graded covering quiver,
each vertex $(i_t,r)$ of $\widetilde\Gamma$ has
the same valency as $i_t$ in $\Gamma$.
In particular, the two vertices
\[
 c=(i_t,p+b_t),\qquad
 d=(i_t,p+d(C)+b_t)
\]
have valency at least three in $\widetilde\Gamma$.
Moreover, $c$ and $d$ are distinct since $d(C)\ne0$,
and both belong to the doubly infinite path with
vertex set $I_p$.

Consider the finite path joining $c$ and $d$
in the above doubly infinite path.
Let $I$ be the union of its vertex set and the
sets of all neighbours of $c$ and $d$ in
$\widetilde\Gamma$.
Then the full subquiver $Q_I$ of $\wtQ$ on $I$
is finite and connected.
Since $I$ contains all the neighbours of $c$ and
$d$, both vertices have valency at least three
in the underlying graph of $Q_I$.

Recall that a Dynkin diagram has at most one
vertex of valency at least three.
It follows that $Q_I$ is not a Dynkin quiver.
Hence $\wtQ$ is not locally Dynkin.

This completes the proof.
\end{proof}

\begin{remark}
For the Kronecker quiver of Example~\ref{ex:kronecker-cycle},
the shifts of the two simple modules generate $\HH$ precisely
when $a_\alpha\ne a_\beta$. If $a_\alpha=a_\beta$, each component
of $\wtQ$ is itself a Kronecker quiver. If $a_\alpha\ne a_\beta$,
the cover has $|a_\alpha-a_\beta|$ components of type $A_\infty^\infty$.
\end{remark}

\section{Graded quivers of type \texorpdfstring{$\widetilde A$}{extended A} and PBW bases}
\label{sec:pbw}

\subsection{The connected components of the cover}

Suppose that the underlying graph of $Q$ is a cycle $C$ with
$d(C)\ne0$. Let $D=|d(C)|$. By Theorem~\ref{thm:graph}, $\CD=\HH$.
Fix a connected component $I$ of $\wtQ$ and identify it with its vertex set.
The proof of the theorem shows that the connected components are
\[
 I_j=\tau^j I,\qquad 0\leq j<D .
\]
In particular, $\tau^D I=I$.
Let $\gamma$ be the automorphism of $I$ given by
the restriction of $\tau^D$ to $I$.

Each vertex of $\wtQ$ can be written uniquely in
the form $\tau^j c$ with $c\in I$ and $0\leq j<D$.
For $c\in I$ and $j\in\Z$, let
\[
 z_{c,j}=z_{\tau^j c}=[S_c[j]].
\]
Then
\begin{equation}\label{eq:period}
 z_{c,j+D}=z_{\gamma c,j}.
\end{equation}
In particular, $z_{c,D}=z_{\gamma c,0}$.
Thus, by Proposition~\ref{prop:lifted} and
Theorem~\ref{thm:graph}, the algebra $\HH$ is
generated by the elements
\[
 z_{c,j},\qquad c\in I,\quad 0\leq j<D,
\]
subject to the relations \eqref{eq:derived-serre}.

When $Q$ consists of two directed paths with a common
source and a common target, this gives an indexing
of the generators similar to that in
\cite[Theorem~4.1]{CY2}.
Our choice of $\gamma$ is determined by the convention
for the grading shift.

In the notation of Lemma~\ref{lem:disjoint}, let $\beta_j=\beta_{I_j}$.
We identify $\rep_k^b(I_j)$ with $\A_{I_j}$.

\begin{proposition}\label{prop:ordered}
Suppose that $D\geq2$.
For $0\leq j<D$, let $B_j$ be the subalgebra of
$\HH$ generated by the elements $z_{c,j}$, $c\in I$.
Then the following assertions hold.
\begin{enumerate}
\item[(a)] The restriction of $L$ induces an
isomorphism of algebras
\[
 L_j\colon
 \mathcal H_{\tw}(\A_{I_j})^{\beta_j}
 \xrightarrow{\ \sim\ } B_j,\qquad
 u_X\longmapsto[X].
\]
\item[(b)] Multiplication induces an isomorphism
of $\K$-vector spaces
\[
 \begin{aligned}
 B_0\otimes_\K B_1\otimes_\K\cdots
 \otimes_\K B_{D-1}
 &\xrightarrow{\ \sim\ }\HH,\\
 x_0\otimes x_1\otimes\cdots\otimes x_{D-1}
 &\longmapsto x_0x_1\cdots x_{D-1}.
 \end{aligned}
\]
\end{enumerate}
\end{proposition}

\begin{proof}
(a) Since $D\geq2$, the connected components $I_j$
and $\tau I_j$ of $\wtQ$ are distinct. Hence
\[
 I_j\cap\tau I_j=\varnothing.
\]
By Lemma~\ref{lem:disjoint}, the restriction of $L$
yields an injective algebra homomorphism
\[
 L_j\colon
 \mathcal H_{\tw}(\A_{I_j})^{\beta_j}
 \longrightarrow\HH.
\]

On the other hand, the underlying graph of $I_j$
is a doubly infinite path.
Thus every finite full subquiver of $I_j$ is a
disjoint union of quivers of type $A$.
By the Ringel--Green theorem,
$\mathcal H_{\tw}(\A_{I_j})$ is generated by the
classes of the simple objects of $\A_{I_j}$.
The same holds after twisting the multiplication
by $\beta_j$.
Since
\[
 L_j(u_{S_{\tau^j c}})=z_{c,j}
 \qquad(c\in I),
\]
the image of $L_j$ is precisely $B_j$.
This proves (a).

(b) By~(a), the classes $[X_j]$ with $[X_j]\in\Iso(\A_{I_j})$
form a basis of $B_j$.
Since $I_0,\ldots,I_{D-1}$ are the connected
components of $\wtQ$, each object $X$ of $\A$
admits a decomposition
\[
 X\cong X_0\oplus X_1\oplus\cdots\oplus X_{D-1},
 \qquad X_j\in\A_{I_j},
\]
where $X_j$ is the restriction of $X$ to $I_j$,
extended by zero to $\wtQ$.
In particular, the isomorphism class of $X$
determines that of each $X_j$.

Moreover, for $i\ne j$, we have
\[
 \Hom_\A(X_i,X_j)=0
 \qquad\text{and}\qquad
 \Ext^1_\A(X_i,X_j)=0.
\]
It follows that
\[
 u_{X_0}*_0u_{X_1}*_0\cdots *_0u_{X_{D-1}}
 =u_X.
\]
Let  $x_j=\dd\,X_j$ for $0\leq j<D$.
By \eqref{eq:word-twist}, we obtain
\[
 u_{X_0}*_\beta u_{X_1}*_\beta\cdots
 *_\beta u_{X_{D-1}}
 =
 \left(
 \prod_{0\leq i<j<D}\beta(x_i,x_j)
 \right)u_X.
\]
Applying Theorem~\ref{thm:associated-graded-hall}
yields
\[
 \sigma_{X_0}\sigma_{X_1}\cdots\sigma_{X_{D-1}}
 =
 \left(
 \prod_{0\leq i<j<D}\beta(x_i,x_j)
 \right)\sigma_X.
\]
Thus, for $n=\lambda(X)$, we have
\[
 [X_0][X_1]\cdots[X_{D-1}]
 -
 \left(
 \prod_{0\leq i<j<D}\beta(x_i,x_j)
 \right)[X]
 \in F_{n-1}\HH.
\]

Since $\beta(x_i,x_j)\ne0$ for all $i,j$,
induction on $n$ shows that the products
\[
 [X_0][X_1]\cdots[X_{D-1}],
 \qquad X_j\in\A_{I_j},
\]
span $\HH$.

To prove their linear independence, suppose that
there is a nontrivial linear relation among these
products.
Let $n$ be the largest value of
$\sum_{j=0}^{D-1}\lambda(X_j)$ occurring in this
relation with a nonzero coefficient.
Taking the image of the relation in
$F_n\HH/F_{n-1}\HH$, we obtain a nontrivial
linear relation among distinct basis elements
$\sigma_X$ of $\gr_F\HH$, a contradiction.
This proves (b).
\end{proof}

\begin{remark}\label{rem:degree-one}
If $D=1$, the quiver $\wtQ$ is connected and $\tau I=I$.
The map $L\colon\HA^\beta\to\HH$ is then defined on the Hall algebra
of a single component. It is not multiplicative. Indeed,
$E_c *_\beta E_{\tau c}=q^{-1}E_{\tau c} *_\beta E_c$,
but the difference $z_cz_{\tau c}-q^{-1}z_{\tau c}z_c$ is nonzero
by \eqref{eq:adjacent}. The proof of Proposition~\ref{prop:lifted}
uses multiplicativity only on pairs $\{c,d\}$ disjoint from
$\{\tau c,\tau d\}$. It treats consecutive shifts separately.
This is why the presentation remains valid for $D=1$.
\end{remark}

\subsection{Graded gentle one-cycle algebras}
Let $A$ be a graded gentle one-cycle algebra of finite
global dimension.
By \cite[Lemma~6.2(a)]{CY1}, the AG-invariant of $A$
is of the form
\[
 \{(p,p+d),(\ell,\ell-d)\}
\]
for some integers $p,\ell\geq1$ and $d\in\Z$.
Moreover, there is a $k$-linear triangle equivalence
\begin{equation}\label{eq:gentle-equivalence}
 \Phi\colon\per(A)
 \xrightarrow{\ \sim\ }\per(\Gamma(p,\ell,d)).
\end{equation}

With our convention for path multiplication we take $Q$ to be the
opposite of the graded quiver in \cite[Section~6]{CY1}. Thus we denote by
\[
 \Gamma(p,\ell,d)=kQ,
\]
where $Q$ consists of two directed paths of lengths
$p$ and $\ell$ with a common source and a common
target and with no other vertices in common.
The distinguished arrow has degree $d$ and all other arrows have
degree zero.
In particular, the underlying graph of $Q$ is a
cycle $C$ with
\[
 |d(C)|=|d|.
\]

For each vertex $i\in Q_0$, let $S_i$ be the
corresponding simple $\Gamma(p,\ell,d)$-module
concentrated in degree zero.
Fix a quasi-inverse $\Phi^{-1}$ of $\Phi$ and let
\[
 T_i=\Phi^{-1}(S_i).
\]

\begin{corollary}\label{cor:gentle}
With the above notation, let $\mathcal C_\Phi$
be the subalgebra of
$\mathcal H_{\tw}(\per(A))$ generated by the elements
\[
 [T_i[r]],\qquad i\in Q_0,\quad r\in\Z.
\]
Then the following assertions hold.
\begin{enumerate}
\item[(a)] The algebra $\mathcal C_\Phi$ has a
presentation with generators
\[
 z^\Phi_c=[T_i[-r]],\qquad
 c=(i,r)\in\wtQ_0,
\]
and relations \eqref{eq:derived-serre}, with
$z_c$ replaced by $z^\Phi_c$.

\item[(b)] We have
\[
 \mathcal C_\Phi=\mathcal H_{\tw}(\per(A))
\]
if and only if $d\ne0$.
\end{enumerate}
\end{corollary}

\begin{proof}
The triangle equivalence \eqref{eq:gentle-equivalence}
induces an isomorphism of algebras
\[
 \begin{aligned}
 \mathcal H_{\tw}(\per(A))
 &\xrightarrow{\ \sim\ }
 \mathcal H_{\tw}(\per(\Gamma(p,\ell,d))),\\
 [X]&\longmapsto[\Phi(X)].
 \end{aligned}
\]
Indeed, $\Phi$ preserves the dimensions of the
morphism spaces and the Euler form.
Moreover, for any $X,Y,M\in\per(A)$, it induces
a bijection
\[
 \Hom_{\per(A)}(X,M)_Y
 \xrightarrow{\ \sim\ }
 \Hom_{\per(\Gamma(p,\ell,d))}
 (\Phi(X),\Phi(M))_{\Phi(Y)}.
\]
Thus the assertion follows from
\eqref{eq:toen-euler}.

Since $\Phi$ commutes with the suspension functors,
we have
\[
 \Phi(T_i[r])\cong S_i[r]
 \qquad(i\in Q_0,\ r\in\Z).
\]
Hence the above isomorphism restricts to an
isomorphism
\[
 \mathcal C_\Phi\xrightarrow{\ \sim\ }\CD,
\]
where $\D=\per(\Gamma(p,\ell,d))$.
Assertion (a) now follows from
Proposition~\ref{prop:lifted}.

Finally, since the underlying graph of $Q$ is
a cycle $C$ with $|d(C)|=|d|$, assertion (b)
follows from Theorem~\ref{thm:graph}.
\end{proof}

\begin{remark}\label{rem:gentle}
The objects $T_i$ depend on $\Phi$. They need not be simple $A$-modules.
For $|d|\geq2$, compare \cite[Theorems~1.1(a) and~4.1]{CY2}.
Corollary~\ref{cor:gentle} also applies for $|d|=1$.
For example, the paths from $S$ to $T$ in
Example~\ref{ex:degree-one-arrow} have degrees zero and one.
Thus \eqref{eq:derived-serre} gives a presentation of the full
twisted derived Hall algebra in that example.
\end{remark}

\subsection{Interval representations}

Suppose again that the underlying graph of $Q$ is a cycle $C$
with $d(C)\ne0$. Following Hou and Ye
\cite{HY1,HY2}, we first consider finite intervals in a component
of $\wtQ$. We shall obtain PBW bases of $\HH$ by applying
Theorem~\ref{thm:associated-graded-hall}.

Let $I$ be a quiver of type $A_\infty^\infty$ with arbitrary orientation.
We denote the Euler form of $\rep_k^b(I)$ by $\chi_0$ as well.
We label its vertices by the integers so that the neighbours of $i$ are
$i-1$ and $i+1$.

For $a,b\in\Z$ with $a\leq b$, let $M[a,b]$
be the representation of $I$ given by
\[
 M[a,b]_i=
 \begin{cases}
 k&\text{if }a\leq i\leq b,\\
 0&\text{otherwise},
 \end{cases}
\]
and, for each arrow $\alpha\colon i\to j$,
\[
 M[a,b]_\alpha=
 \begin{cases}
 \operatorname{id}_k
 &\text{if }a\leq i,j\leq b,\\
 0&\text{otherwise}.
 \end{cases}
\]
We call $M[a,b]$ the interval representation
associated with $[a,b]$.
In particular, $M[a,a]=S_a$.

Let $J_n$ be the full subquiver of $I$ on $-n,\ldots,n$.
Each $J_n$ is of type $A_{2n+1}$, and every finite-dimensional
representation of $I$ is supported on some $J_n$.
We have the following description.

\begin{lemma}[\cite{CY2,HY1,HY2}]
\label{lem:interval-representations}
The representations
\[
 M[a,b],\qquad a,b\in\Z,\quad a\leq b,
\]
form a complete set of representatives of
the isomorphism classes of indecomposable
objects of $\rep_k^b(I)$.
Moreover,
\[
 \End_{\rep_k^b(I)}(M[a,b])\cong k
\]
and
\[
 \Ext^1_{\rep_k^b(I)}(M[a,b],M[a,b])=0.
\]
\end{lemma}





\subsection{PBW bases for the Ringel--Hall algebra}

Let $\mathcal B=\rep_k^b(I)$ and $\mathcal B_n=\rep_k(J_n)$.
For $m\leq n$, extension by zero identifies $\mathcal B_m$ with a
full subcategory of $\mathcal B_n$ closed under subobjects, quotients
and extensions. Hence it preserves the Hall numbers and the Euler form.
We obtain inclusions
\[
 \HH_{\tw}(\mathcal B_m)\subseteq\HH_{\tw}(\mathcal B_n)
 \subseteq\HH_{\tw}(\mathcal B).
\]
Since every object has finite support, these inclusions yield
the direct limit description of Hou and Ye \cite{HY1,HY2}
\begin{equation}\label{eq:hall-direct-limit}
 \varinjlim_n\mathcal H_{\tw}(\mathcal B_n)
 \xrightarrow{\ \sim\ }
 \mathcal H_{\tw}(\mathcal B).
\end{equation}

In particular, since each $J_n$ is of Dynkin
type, the Ringel--Green theorem yields
\[
 \mathcal C_{\tw}(\mathcal B)
 =
 \mathcal H_{\tw}(\mathcal B).
\]

We next recall a triangularity property
of Hall multiplication.
The argument applies to any finitary hereditary $k$-linear
abelian category $\mathcal B$. For $X\in\mathcal B$, let
\[
 d_X=\dim_k\End_{\mathcal B}(X).
\]

\begin{lemma}\label{lem:hall-triangularity}
Let $X_1,\ldots,X_t$ be objects of $\mathcal B$
and let
\[
 X=X_1\oplus\cdots\oplus X_t.
\]
Then
\[
 u_{X_1}*_0\cdots *_0u_{X_t}
 =
 c_Xu_X+
 \sum_{d_M<d_X}c_Mu_M,
\]
where $c_X\ne0$.
\end{lemma}

\begin{proof}
Suppose that the coefficient of $u_M$ in
the above product is nonzero.
Then $M$ admits a filtration
\[
 0=M_0\subseteq M_1\subseteq\cdots
 \subseteq M_t=M
\]
such that
\[
 M_i/M_{i-1}\cong X_i
 \qquad(1\leq i\leq t).
\]

For each $i$, we have a short exact sequence
\begin{equation}\label{eq:pbw-filtration}
 0\longrightarrow M_{i-1}
 \longrightarrow M_i
 \longrightarrow X_i
 \longrightarrow0.
\end{equation}
Applying $\Hom_{\mathcal B}(V,-)$, we obtain
\[
 \begin{aligned}
 \dim_k\Hom_{\mathcal B}(V,M_i)
 \leq{}&
 \dim_k\Hom_{\mathcal B}(V,M_{i-1})\\
 &+\dim_k\Hom_{\mathcal B}(V,X_i)
 \end{aligned}
\]
for every $V\in\mathcal B$.
It follows that
\begin{equation}\label{eq:pbw-hom-first}
 \dim_k\Hom_{\mathcal B}(V,M)
 \leq
 \dim_k\Hom_{\mathcal B}(V,X).
\end{equation}

Similarly, applying $\Hom_{\mathcal B}(-,V)$
to \eqref{eq:pbw-filtration}, we obtain
\begin{equation}\label{eq:pbw-hom-second}
 \dim_k\Hom_{\mathcal B}(M,V)
 \leq
 \dim_k\Hom_{\mathcal B}(X,V).
\end{equation}

Suppose that $M\not\cong X$.
Then at least one of the short exact sequences
\eqref{eq:pbw-filtration} does not split.
Fix such an index $i$.
The projection
\[
 X\longrightarrow X_i
\]
does not belong to the image of
\[
 \Hom_{\mathcal B}(X,M_i)
 \longrightarrow
 \Hom_{\mathcal B}(X,X_i).
\]
Indeed, otherwise its restriction to the
direct summand $X_i$ would give a section
of the epimorphism $M_i\to X_i$.
Hence the inequality in
\eqref{eq:pbw-hom-first} is strict for $V=X$.

Together with \eqref{eq:pbw-hom-second},
this gives
\[
 \begin{aligned}
 d_M
 &=\dim_k\Hom_{\mathcal B}(M,M)\\
 &\leq\dim_k\Hom_{\mathcal B}(X,M)\\
 &<\dim_k\Hom_{\mathcal B}(X,X)\\
 &=d_X.
 \end{aligned}
\]

Finally, the direct sum $X$ admits the filtration
\[
 0\subseteq X_1\subseteq X_1\oplus X_2
 \subseteq\cdots\subseteq X.
\]
Thus the coefficient of $u_X$ is nonzero.
\end{proof}

We now obtain a PBW basis of the Ringel--Hall
algebra of $I$.

\begin{proposition}\label{prop:pbw-infinite}
Let
\[
 \mathcal M=
 \{M[a,b]\mid a,b\in\Z,\ a\leq b\}.
\]
Fix a total order on $\mathcal M$.
Then the ordered monomials
\[
 u_{M_1}^{n_1}\cdots u_{M_t}^{n_t},
 \qquad
 M_1<\cdots<M_t,\quad
 M_i\in\mathcal M,\quad n_i\geq1,
\]
together with $\one$, form a $\K$-basis of
$\mathcal H_{\tw}(\mathcal B)$.
Here the products are taken with respect
to $*_0$.
\end{proposition}

\begin{proof}
For each $n\geq0$, let
\[
 \mathcal M_n=
 \{M[a,b]\mid -n\leq a\leq b\leq n\}.
\]
We equip $\mathcal M_n$ with the order induced
by that on $\mathcal M$.

By the Krull--Schmidt theorem, every nonzero
object $X$ of $\mathcal B_n$ admits a unique
decomposition, up to isomorphism,
\[
 X\cong
 M_1^{\oplus n_1}\oplus\cdots
 \oplus M_t^{\oplus n_t},
\]
where
\[
 M_1<\cdots<M_t,\qquad
 M_i\in\mathcal M_n,\qquad n_i\geq1.
\]
By Lemma~\ref{lem:hall-triangularity},
we have
\[
 u_{M_1}^{n_1}\cdots u_{M_t}^{n_t}
 =
 c_Xu_X+
 \sum_{d_Y<d_X}c_Yu_Y,
 \qquad c_X\ne0.
\]

For each fixed dimension vector, there are
only finitely many isomorphism classes of
representations of $J_n$.
Ordering these isomorphism classes according
to the dimensions of their endomorphism
algebras, we obtain a triangular transition
matrix with nonzero diagonal entries.
Thus the ordered monomials in the $u_M$,
$M\in\mathcal M_n$, form a basis of
$\mathcal H_{\tw}(\mathcal B_n)$.

For $m\leq n$, the inclusion
\[
 \mathcal H_{\tw}(\mathcal B_m)
 \longrightarrow
 \mathcal H_{\tw}(\mathcal B_n)
\]
sends each of these ordered monomials to
the same monomial in
$\mathcal H_{\tw}(\mathcal B_n)$.
The assertion now follows from
\eqref{eq:hall-direct-limit}.
\end{proof}

The argument works for every orientation of $I$ and every total order
on $\mathcal M$.

\subsection{PBW bases for the derived Hall algebra}

Let $I$ again be a fixed component of $\wtQ$. Its translates
$I_j=\tau^j I$, $0\leq j<D$, are the components of the cover.
We regard each interval representation $M[a,b]$ of $I$ as an object
of $\A$ by extension by zero.
Let
\[
 \mathcal M_Q=
 \{\tau^jM[a,b]\mid
 a,b\in\Z,\ a\leq b,\ 0\leq j<D\}.
\]
By Lemma~\ref{lem:interval-representations},
the elements of $\mathcal M_Q$ form a complete
set of representatives of the isomorphism
classes of indecomposable objects of $\A$.

Fix a total order on $\mathcal M_Q$.

\begin{lemma}\label{lem:pbw-cover-twist}
The ordered monomials
\[
 u_{M_1}^{n_1}\cdots u_{M_t}^{n_t},
 \qquad
 M_1<\cdots<M_t,\quad
 M_i\in\mathcal M_Q,\quad n_i\geq1,
\]
together with $\one$, form a $\K$-basis of
$\HA^\beta$.
Here the products are taken with respect
to $*_\beta$.
\end{lemma}

\begin{proof}
Since distinct connected components of
$\wtQ$ have no arrows between them, we have
an isomorphism of algebras
\[
 \HA\cong
 \bigotimes_{j=0}^{D-1}
 \mathcal H_{\tw}(\rep_k^b(I_j)).
\]
By Proposition~\ref{prop:pbw-infinite}, the
ordered monomials in the $u_M$,
$M\in\mathcal M_Q$, form a basis of $\HA$.
Here we use the fact that the Hall subalgebras
corresponding to distinct connected components
commute.

By \eqref{eq:word-twist}, replacing $*_0$ by $*_\beta$ multiplies each
ordered monomial by a nonzero scalar. The resulting monomials therefore
form a basis of $\HA^\beta$.
\end{proof}

By Lemma~\ref{lem:totalization}(a), $\iota(\tau^jM[a,b])$ is isomorphic
to $(\iota M[a,b])[j]$. We shall therefore use the family
\[
 \mathcal I=
 \{M[a,b][j]\mid
 a,b\in\Z,\ a\leq b,\ 0\leq j<D\}.
\]
We equip $\mathcal I$ with the total order
induced by that on $\mathcal M_Q$.

\begin{theorem}\label{thm:pbw-derived}\label{thm:intro-pbw}
Suppose that the underlying graph of $Q$ is a cycle $C$ with $d(C)\ne0$.
For any total order on $\mathcal I$, the ordered monomials
\[
 [M_1]^{n_1}\cdots[M_t]^{n_t},
 \qquad
 M_1<\cdots<M_t,\quad
 M_i\in\mathcal I,\quad n_i\geq1,
\]
together with $\one$, form a $\K$-basis
of $\HH$.

Moreover, the monomials satisfying
\[
 \sum_{i=1}^t n_i\lambda(M_i)\leq a,
\]
together with $\one$, form a basis of
$F_a\HH$ for each $a\geq0$.
\end{theorem}

\begin{proof}
By Lemma~\ref{lem:pbw-cover-twist} and
Theorem~\ref{thm:associated-graded-hall},
the ordered monomials
\[
 \sigma_{M_1}^{n_1}\cdots\sigma_{M_t}^{n_t},
 \qquad
 M_1<\cdots<M_t,\quad
 M_i\in\mathcal I,\quad n_i\geq1,
\]
together with $\one$, form a homogeneous
basis of $\gr_F\HH$.

For an ordered monomial
\[
 u=[M_1]^{n_1}\cdots[M_t]^{n_t},
\]
let
\[
 a=\sum_{i=1}^t n_i\lambda(M_i).
\]
By the multiplicativity of the filtration,
we have $u\in F_a\HH$.
Its image in $F_a\HH/F_{a-1}\HH$ is
\[
 \sigma_{M_1}^{n_1}\cdots\sigma_{M_t}^{n_t}.
\]

Let $f\in F_a\HH$. Its image in $F_a\HH/F_{a-1}\HH$ is a linear
combination of the images of the ordered monomials of degree $a$.
Subtracting the same linear combination from $f$ gives an element
of $F_{a-1}\HH$. Since $F_0\HH=\K\one$, induction on $a$ proves the
spanning assertion.

If there were a nontrivial linear relation among the ordered monomials,
take the largest degree $a$ occurring with nonzero coefficient.
The image of the relation in $F_a\HH/F_{a-1}\HH$ would be a nontrivial
relation among distinct elements of a basis. This proves linear
independence. The assertion for $\HH$ follows since $F$ is exhaustive.
\end{proof}

\begin{corollary}\label{cor:pbw-degree-one}
Suppose that the underlying graph of $Q$
is a cycle $C$ with $|d(C)|=1$.
Then, for any total order on
\[
 \{M[a,b]\mid a,b\in\Z,\ a\leq b\},
\]
the ordered monomials in the elements
$[M[a,b]]$, together with $\one$, form
a $\K$-basis of $\HH$.
\end{corollary}

\begin{proof}
In this case, $\wtQ$ is connected by
Theorem~\ref{thm:graph}.
Thus the assertion follows from
Theorem~\ref{thm:pbw-derived} by taking $D=1$.
\end{proof}

For $D\geq2$, Proposition~\ref{prop:ordered} also gives a PBW basis
by multiplying bases of the $B_j$ in order. Theorem~\ref{thm:pbw-derived}
does not require us to order the factors by components.

\begin{example}\label{ex:pbw-degree-one}
For the grading of $K_{2,2}$ in Example~\ref{ex:degree-one-arrow},
we have $|d(C)|=1$. The vertices of the connected cover can be
numbered by the integers by lettting
\[
 \begin{aligned}
 c_{4p}&=(S,p),\\
 c_{4p+1}&=(Q_1,p),\\
 c_{4p+2}&=(T,p+1),\\
 c_{4p+3}&=(P_1,p+1).
 \end{aligned}
\]
The arrows are given by
\[
 c_{4p}\longrightarrow c_{4p+1}
 \longrightarrow c_{4p+2}
 \longleftarrow c_{4p+3}
 \longleftarrow c_{4p+4}.
\]

For $a,b\in\Z$ with $a\leq b$, let $M[a,b]$
be the interval representation supported on
\[
 c_a,c_{a+1},\ldots,c_b.
\]
In particular,
\[
 \begin{aligned}
 M[0,0]&=S_S,\\
 M[1,1]&=S_{Q_1},\\
 M[2,2]&=S_T[-1],\\
 M[3,3]&=S_{P_1}[-1]
 \end{aligned}
\]
in $\D$.

Since $\tau c_i=c_{i-4}$, we have
\[
 \tau M[a,b]\cong M[a-4,b-4].
\]
Hence
\[
 M[a,b][r]\cong M[a-4r,b-4r]
 \qquad(r\in\Z)
\]
in $\D$.

By Corollary~\ref{cor:pbw-degree-one},
the ordered monomials in the elements
\[
 [M[a,b]],\qquad a,b\in\Z,\quad a\leq b,
\]
together with $\one$, form a PBW basis of
$\HH$.

Moreover,
\[
 \lambda(M[a,b])=b-a+1.
\]
Thus the filtration degree of an ordered
monomial
\[
 [M[a_1,b_1]]^{n_1}
 \cdots
 [M[a_t,b_t]]^{n_t}
\]
is given by
\[
 \sum_{i=1}^t n_i(b_i-a_i+1).
\]
\end{example}

\section{Green's comultiplication and the associated graded algebra}
\label{sec:green}

The isomorphism $\Theta$ allows us to use Green's formula on the
associated graded algebra. We first determine the multiplication on
the tensor square for which the new comultiplication is an algebra
homomorphism. We then compare the result with the filtered algebra.

\subsection{The twist of Green's comultiplication}

For $X\in\A$, let $a_X=|\Aut_\A(X)|$.
With the order of factors used in Section~\ref{sec:filtration},
Green's comultiplication \cite{Green} is given by
\begin{equation}\label{eq:green-comultiplication}
 \Delta_0(u_M)
 =
 \sum_{[X],[Y]}
 v^{\chi_0(Y,X)}
 \frac{a_Xa_Y}{a_M}
 g_{X,Y}^M u_X\otimes u_Y.
\end{equation}
The counit is given by
\[
 \eps(u_M)=
 \begin{cases}
  1&\text{if }M=0,\\
  0&\text{otherwise}.
 \end{cases}
\]

Let $B$ be a $\Lambda$-graded $\K$-algebra and
$\rho$ a bicharacter on $\Lambda$.
We denote by $B\otimes_\rho B$ the tensor product
$B\otimes_\K B$ with multiplication
\[
 (f_1\otimes f_2)(g_1\otimes g_2)
 =
 \rho(x_2,y_1)f_1g_1\otimes f_2g_2,
\]
where $f_i$ and $g_i$ are homogeneous elements
of degrees $x_i$ and $y_i$, respectively.

For $x,y\in\Lambda$, let
\[
 \rho_0(x,y)=v^{(x,y)_0}.
\]
Our convention for submodules reverses both the usual product with
quotient first and the order of the two factors in the coproduct.
The factor in Green's formula is unchanged, since $\rho_0$ is
symmetric. All objects in a given product are supported on the
union of the supports of the two factors. We may thus apply Green's
formula to the corresponding finite full subquiver. It follows that
\[
 \Delta_0\colon
 \HA\longrightarrow\HA\otimes_{\rho_0}\HA
\]
is an algebra homomorphism.

We now consider the effect of the twist by $\beta$
on Green's comultiplication.
Let
\begin{equation}\label{eq:rho}
 \rho(x,y)=\rho_0(x,y)s(x,y)=v^{(x,y)_0+\omega(x,y)}.
\end{equation}
For $f\in\HA$ let $(\Delta_0 f)_{x,y}$ denote the component of
$\Delta_0(f)$ of bidegree $(x,y)$. Define $\Delta_\beta$ by
\begin{equation}\label{eq:twisted-comultiplication}
 (\Delta_\beta f)_{x,y}=\beta(x,y)^{-1}(\Delta_0 f)_{x,y}.
\end{equation}
Thus we twist multiplication by $v^\varphi$ and comultiplication by
$v^{-\varphi}$. This is the construction of Rosso and Savage
\cite[Proposition~5.1]{RS}, applied on each finite set of vertices.
We include the calculation to specify the order of the tensor factors.

\begin{lemma}\label{lem:twisted-green}
The following assertions hold.
\begin{enumerate}
\item[(a)] The map $\Delta_\beta$ is coassociative
and has counit $\eps$.
\item[(b)] The map
\[
 \Delta_\beta\colon
 \HA^\beta\longrightarrow
 \HA^\beta\otimes_\rho\HA^\beta
\]
is an algebra homomorphism.
\end{enumerate}
\end{lemma}

\begin{proof}
(a) By \eqref{eq:twisted-comultiplication}, the component of
$(\Delta_\beta\otimes1)\Delta_\beta(f)$ of degree $(x,y,z)$ is
the corresponding component of $(\Delta_0\otimes1)\Delta_0(f)$
multiplied by
\[
 \bigl(\beta(x,y)\beta(x+y,z)\bigr)^{-1}.
\]
For $(1\otimes\Delta_\beta)\Delta_\beta(f)$ the factor is
$\bigl(\beta(y,z)\beta(x,y+z)\bigr)^{-1}$. These factors agree
since $\beta$ is a bicharacter.
Coassociativity follows from that of $\Delta_0$. The counit is
unchanged since $\beta(x,0)=\beta(0,x)=1$.

(b) Let $f,g$ be homogeneous of degrees $x,y$, respectively.
We denote by
\[
 \Delta_0(f)=\sum f_1\otimes f_2,\qquad
 \Delta_0(g)=\sum g_1\otimes g_2,
\]
where all the $f_i$ and $g_i$ are homogeneous.
Let
\[
 x_i=\deg_\Lambda f_i,\qquad
 y_i=\deg_\Lambda g_i,\qquad i=1,2.
\]
Thus
\[
 x=x_1+x_2,\qquad y=y_1+y_2.
\]

By Green's formula,
\[
 \Delta_0(f*_0g)
 =
 \sum\rho_0(x_2,y_1)
 (f_1*_0g_1)\otimes(f_2*_0g_2).
\]
Since $f_i*_0g_i$ has degree $x_i+y_i$,
it follows that
\begin{equation}\label{eq:green-twisted-product}
 \begin{aligned}
 \Delta_\beta(f*_\beta g)
 &=
 \beta(x,y)\Delta_\beta(f*_0g)\\
 &=
 \sum\rho_0(x_2,y_1)
 \frac{\beta(x,y)}
      {\beta(x_1+y_1,x_2+y_2)}\\
 &\qquad{}\cdot
 (f_1*_0g_1)\otimes(f_2*_0g_2).
 \end{aligned}
\end{equation}

Bilinearity of $\varphi$ gives
\[
 \frac{\beta(x,y)}{\beta(x_1+y_1,x_2+y_2)}
 =s(x_2,y_1)
 \frac{\beta(x_1,y_1)\beta(x_2,y_2)}
      {\beta(x_1,x_2)\beta(y_1,y_2)} .
\]
Thus \eqref{eq:green-twisted-product} becomes
\[
 \begin{aligned}
 \Delta_\beta(f *_\beta g)
 &=\sum
 \frac{\rho(x_2,y_1)}
      {\beta(x_1,x_2)\beta(y_1,y_2)}
 (f_1 *_\beta g_1)\otimes(f_2 *_\beta g_2)\\
 &=\Delta_\beta(f)\Delta_\beta(g)
 \end{aligned}
\]
in $\HA^\beta\otimes_\rho\HA^\beta$.
Also $\Delta_\beta(\one)=\one\otimes\one$.
\end{proof}

\subsection{The braided Hopf algebra}

Via $\Theta$ the algebra $\gr_F\HH$ acquires the $\Lambda^+$-grading
$\deg_\Lambda\sigma_X=\dd\,X$. On homogeneous tensors of degrees $x,y$
we use the braiding $f\otimes g\mapsto\rho(x,y)g\otimes f$.

\begin{theorem}\label{thm:green-graded}
Let $Q$ be a finite acyclic graded quiver.
The following assertions hold.
\begin{enumerate}
\item[(a)] The algebra $\gr_F\HH$ is a braided
Hopf algebra with respect to the braiding given by
$\rho$.
Its comultiplication is given by
\begin{equation}\label{eq:green-graded}
 \Delta_{\gr}(\sigma_M)
 =
 \sum_{[X],[Y]}
 \beta(x,y)^{-1}v^{\chi_0(Y,X)}
 \frac{a_Xa_Y}{a_M}
 g_{X,Y}^M
 \sigma_X\otimes\sigma_Y,
\end{equation}
where $x=\dd\,X$ and $y=\dd\,Y$.
Its counit is given by
\[
 \eps_{\gr}(\sigma_M)=
 \begin{cases}
  1&\text{if }M=0,\\
  0&\text{otherwise}.
 \end{cases}
\]

\item[(b)] The map $\Theta$ is an isomorphism
of braided Hopf algebras.

\item[(c)] The subalgebra $\gr_F\CD$ is a braided
Hopf subalgebra of $\gr_F\HH$.
Moreover, for each $c\in\wtQ_0$, we have
\[
 \Delta_{\gr}(\sigma_{S_c})
 =
 \sigma_{S_c}\otimes\one
 +\one\otimes\sigma_{S_c}
\]
and
\[
 \mathcal S_{\gr}(\sigma_{S_c})=-\sigma_{S_c},
\]
where $\mathcal S_{\gr}$ denotes the antipode
of $\gr_F\HH$.
\end{enumerate}
\end{theorem}

\begin{proof}
By Lemma~\ref{lem:twisted-green}, $\HA^\beta$ is a braided bialgebra.
The grading by $\htg$ is nonnegative, and the component of degree
zero is $\K\one$. We construct the antipode by induction on this degree.
Let $\mathcal S_\beta(\one)=\one$. For homogeneous $f$ of positive
degree , we denote by
\[
 \Delta_\beta(f)=f\otimes\one+\one\otimes f+\sum f'\otimes f'',
\]
where $f'$ and $f''$ have positive degrees strictly less than that
of $f$. Define
\begin{equation}\label{eq:antipode}
 \mathcal S_\beta(f)
 =
 -f-\sum\mathcal S_\beta(f')*_\beta f''.
\end{equation}
For the convolution product $u\star w=m_\beta(u\otimes w)\Delta_\beta$
on $\End_\K(\HA^\beta)$, the recursion says that
$\mathcal S_\beta\star\operatorname{Id}=\eta\eps$,
where $m_\beta$ and $\eta$ are the multiplication and unit.
Likewise, $\mathcal T(\one)=\one$ and
$\mathcal T(f)=-f-\sum f' *_\beta\mathcal T(f'')$ give a right
inverse. Associativity of convolution yields
\[
 \mathcal S_\beta
 =\mathcal S_\beta\star(\operatorname{Id}\star\mathcal T)
 =(\mathcal S_\beta\star\operatorname{Id})\star\mathcal T
 =\mathcal T .
\]
Thus $\mathcal S_\beta$ is the antipode.
We now define
\[
 \begin{aligned}
 \Delta_{\gr}
 &=(\Theta\otimes\Theta)\circ
   \Delta_\beta\circ\Theta^{-1},\\
 \eps_{\gr}
 &=\eps\circ\Theta^{-1},\\
 \mathcal S_{\gr}
 &=\Theta\circ\mathcal S_\beta\circ\Theta^{-1}.
 \end{aligned}
\]
Since $\Theta$ is an isomorphism of
$\Lambda^+$-graded algebras, it preserves the
braiding given by $\rho$.
Formula~\eqref{eq:green-graded} follows from
\eqref{eq:green-comultiplication} and
\eqref{eq:twisted-comultiplication}.
This proves (a) and (b).

The only submodules of $S_c$ are $0$ and $S_c$. Thus
\[
 \Delta_\beta(u_{S_c})=u_{S_c}\otimes\one+\one\otimes u_{S_c},
 \qquad \mathcal S_\beta(u_{S_c})=-u_{S_c}.
\]
Since $\Delta_\beta$ is multiplicative, it maps $\CA^\beta$ into
$\CA^\beta\otimes_\rho\CA^\beta$. By induction in \eqref{eq:antipode},
$\mathcal S_\beta$ also preserves $\CA^\beta$.
Now apply Proposition~\ref{prop:lifted} to obtain~(c).
\end{proof}

\begin{remark}\label{rem:ringel-serre}
We compare \eqref{eq:graded-serre} with Ringel's quantum Serre elements
\cite[Theorem~3.1]{RingelSerre}. In the notation of
\cite[\S\,1]{RingelSerre}, the product on the tensor square has the factor
$v^{\chi'(x_1,y_2)+\chi''(x_2,y_1)}$. In our case
\[
 \chi'=0,\qquad \chi''(x,y)=(x,y)_0+\omega(x,y).
\]
Thus Ringel's form $\eta$ is given by
\[
 \eta(x,y)=\chi'(x,y)-\chi''(y,x)=-(x,y)_0+\omega(x,y).
\]
For $c\ne d$, let $w=\omega(e_c,e_d)$. We obtain
\[
 \eta(e_c,e_c)=-2,\quad
 \eta(e_c,e_d)=m_{cd}+w,\quad
 \eta(e_d,e_c)=m_{cd}-w .
\]
It follows that the parameters denoted by $m,d,e$ in
\cite[Theorem~3.1]{RingelSerre} are $m_{cd},-1,-w$, respectively.
The symmetric quantum binomial coefficients are invariant under
$v\mapsto v^{-1}$. Since $v^w=s_{cd}$, Ringel's element is
\[
 \sum_{p=0}^{N}(-1)^p s_{cd}^{-p}\qbin{N}{p}
 \theta_c^p\theta_d\theta_c^{N-p},
 \qquad N=1+m_{cd}.
\]
Ringel proves that this element belongs to the left radical of the
Drinfeld form on the free algebra. Substituting $p=N-j$ and multiplying
by $(-s_{cd})^N$ gives the polynomial in \eqref{eq:graded-serre}.
Lemma~\ref{lem:twisted-serre} proves that these polynomials give a
presentation of $\CA^\beta$. Proposition~\ref{prop:lifted} determines
the corresponding relations in $\CD$, including the constant terms.
\end{remark}

\subsection{The extended Hall algebra}

We adjoin the group algebra of $\Lambda$ to obtain an ordinary Hopf
algebra. Let $B=\gr_F\HH$ and let
\[
 B=\bigoplus_{x\in\Lambda^+}B_x.
\]
Let $\K[\Lambda]$ be the group algebra of $\Lambda$
with basis $\{K_a\mid a\in\Lambda\}$ and
multiplication
\[
 K_aK_b=K_{a+b},\qquad a,b\in\Lambda.
\]
In particular,
\[
 K_0=\one,\qquad K_a^{-1}=K_{-a}.
\]

Let
\[
 \widehat B=B\otimes_\K\K[\Lambda]
\]
as a $\K$-vector space.
We write $fK_a$ for $f\otimes K_a$.
Define a multiplication on $\widehat B$ by
\begin{equation}\label{eq:extended-product}
 (fK_a)(gK_b)
 =
 \rho(a,y)fgK_{a+b},
\end{equation}
where $f\in B_x$, $g\in B_y$ and $a,b\in\Lambda$.
The associativity of this multiplication follows
from the equality
\[
 \rho(a,y)\rho(a+b,z)
 =
 \rho(b,z)\rho(a,y+z).
\]
Thus $\widehat B$ is an associative algebra with
identity $\one K_0$.

We identify $B$ and $\K[\Lambda]$ with the
subalgebras $B\otimes K_0$ and
$\one\otimes\K[\Lambda]$ of $\widehat B$,
respectively.
By \eqref{eq:extended-product}, we have
\begin{equation}\label{eq:extended-commutation}
 K_afK_{-a}=\rho(a,x)f
 \qquad(a\in\Lambda,\ f\in B_x).
\end{equation}

For a homogeneous element $f\in B_x$, let
\[
 \Delta_{\gr}(f)=\sum f_1\otimes f_2,
 \qquad f_i\in B_{x_i}.
\]
Thus $x=x_1+x_2$.

\begin{proposition}\label{prop:extended-hopf}
The algebra $\widehat B$ is a Hopf algebra with
comultiplication, counit and antipode given by
\begin{equation}\label{eq:extended-hopf}
 \begin{aligned}
 \widehat\Delta(fK_a)
 &=
 \sum f_1K_{a+x_2}\otimes f_2K_a,\\
 \widehat\eps(fK_a)
 &=
 \eps_{\gr}(f),\\
 \widehat{\mathcal S}(fK_a)
 &=
 K_{-a-x}\mathcal S_{\gr}(f),
 \end{aligned}
\end{equation}
where $a\in\Lambda$ and $f\in B_x$.
In particular, for each $a\in\Lambda$, we have
\[
 \widehat\Delta(K_a)=K_a\otimes K_a,\qquad
 \widehat\eps(K_a)=1,\qquad
 \widehat{\mathcal S}(K_a)=K_{-a}.
\]
\end{proposition}

\begin{proof}
We first show that $\widehat\Delta$ is an algebra
homomorphism.
Let $f\in B_x$ and $g\in B_y$ be homogeneous.
Let
\[
 \Delta_{\gr}(f)=\sum f_1\otimes f_2,\qquad
 \Delta_{\gr}(g)=\sum g_1\otimes g_2,
\]
where $f_i\in B_{x_i}$ and $g_i\in B_{y_i}$.

By Theorem~\ref{thm:green-graded}, we have
\[
 \Delta_{\gr}(fg)
 =
 \sum\rho(x_2,y_1)f_1g_1\otimes f_2g_2.
\]
Since $f_2g_2$ has degree $x_2+y_2$,
we obtain
\begin{equation}\label{eq:extended-delta-product}
 \widehat\Delta(fg)
 =
 \sum\rho(x_2,y_1)
 f_1g_1K_{x_2+y_2}\otimes f_2g_2.
\end{equation}

By \eqref{eq:extended-commutation},
$K_{x_2}g_1=\rho(x_2,y_1)g_1K_{x_2}$. Consequently
\[
 \widehat\Delta(f)\widehat\Delta(g)
 =\sum f_1K_{x_2}g_1K_{y_2}\otimes f_2g_2
 =\widehat\Delta(fg).
\]
The elements $K_a\otimes K_a$ satisfy the group law. Conjugation by
$K_a\otimes K_a$ multiplies each summand of $\widehat\Delta(f)$ by
$\rho(a,x_1)\rho(a,x_2)=\rho(a,x)$. Thus $\widehat\Delta$ also preserves
\eqref{eq:extended-commutation} and is an algebra homomorphism.

We write the iterated comultiplication of $f$ in $B$ as
$\sum f_1\otimes f_2\otimes f_3$, where $f_i$ has degree $x_i$.
Using \eqref{eq:extended-hopf}, we obtain
\[
 \begin{aligned}
 &(\widehat\Delta\otimes\operatorname{id})
 \widehat\Delta(fK_a)\\
 &\qquad=
 \sum f_1K_{a+x_2+x_3}
 \otimes f_2K_{a+x_3}\otimes f_3K_a\\
 &\qquad=
 (\operatorname{id}\otimes\widehat\Delta)
 \widehat\Delta(fK_a).
 \end{aligned}
\]
Thus $\widehat\Delta$ is coassociative.

The counit identities follow from those for $\eps_{\gr}$, since
$\eps_{\gr}(f_i)=0$ for $x_i\ne0$. Moreover,
\[
 \widehat\eps((fK_a)(gK_b))
 =\rho(a,y)\eps_{\gr}(f)\eps_{\gr}(g)
 =\widehat\eps(fK_a)\widehat\eps(gK_b).
\]
The last equality uses $\rho(a,0)=1$. This proves that $\widehat B$
is a bialgebra.
Finally, we verify the antipode identities.
Let $\widehat m$ denote the multiplication of
$\widehat B$.
Using \eqref{eq:extended-hopf}, we obtain
\[
 \begin{aligned}
 &\widehat m
 (\widehat{\mathcal S}\otimes\operatorname{id})
 \widehat\Delta(fK_a)\\
 &=
 \sum\widehat{\mathcal S}
 (f_1K_{a+x_2})f_2K_a\\
 &=
 \sum K_{-a-x_1-x_2}
 \mathcal S_{\gr}(f_1)f_2K_a\\
 &=
 K_{-a-x}
 \left(\sum\mathcal S_{\gr}(f_1)f_2\right)K_a\\
 &=
 \eps_{\gr}(f)K_{-x}\\
 &=
 \widehat\eps(fK_a)\one.
 \end{aligned}
\]
The last equality follows from the fact that
$\eps_{\gr}(f)=0$ unless $x=0$.

Similarly,
\[
 \begin{aligned}
 &\widehat m
 (\operatorname{id}\otimes\widehat{\mathcal S})
 \widehat\Delta(fK_a)\\
 &=
 \sum f_1K_{a+x_2}
 \widehat{\mathcal S}(f_2K_a)\\
 &=
 \sum f_1K_{a+x_2}K_{-a-x_2}
 \mathcal S_{\gr}(f_2)\\
 &=
 \sum f_1\mathcal S_{\gr}(f_2)\\
 &=
 \widehat\eps(fK_a)\one.
 \end{aligned}
\]
Thus $\widehat{\mathcal S}$ is the antipode of
$\widehat B$.
\end{proof}

Let $\widehat{\mathcal C}$ be the subalgebra of
$\widehat B$ generated by the elements
\[
 \sigma_{S_c},\quad K_a,\qquad
 c\in\wtQ_0,\quad a\in\Lambda.
\]

\begin{corollary}\label{cor:extended-composition}
The algebra $\widehat{\mathcal C}$ is a Hopf
subalgebra of $\widehat B$.
For each $c\in\wtQ_0$ and $a\in\Lambda$, we have
\[
 K_a\sigma_{S_c}K_{-a}
 =
 v^{(a,e_c)_0}s(a,e_c)\sigma_{S_c}.
\]
Moreover,
\[
 \begin{aligned}
 \widehat\Delta(\sigma_{S_c})
 &=
 \sigma_{S_c}\otimes\one
 +K_{e_c}\otimes\sigma_{S_c},\\
 \widehat\eps(\sigma_{S_c})
 &=0,\\
 \widehat{\mathcal S}(\sigma_{S_c})
 &=-K_{-e_c}\sigma_{S_c}.
 \end{aligned}
\]
\end{corollary}

\begin{proof}
The first equality follows from
\eqref{eq:rho} and \eqref{eq:extended-commutation}.

By Theorem~\ref{thm:green-graded}, we have
\[
 \Delta_{\gr}(\sigma_{S_c})
 =
 \sigma_{S_c}\otimes\one
 +\one\otimes\sigma_{S_c}
\]
and
\[
 \mathcal S_{\gr}(\sigma_{S_c})=-\sigma_{S_c}.
\]
Since $\deg_\Lambda\sigma_{S_c}=e_c$,
the remaining equalities follow from
Proposition~\ref{prop:extended-hopf}.
In particular, $\widehat{\mathcal C}$ is closed
under the comultiplication and the antipode.
\end{proof}

Thus $K_{e_c}$ is group-like and $\sigma_{S_c}$ is skew primitive.
The same $s_{cd}$ occurs in the conjugation of $\sigma_{S_d}$
by $K_{e_c}$ and in the Serre relation \eqref{eq:graded-serre}.

\subsection{The filtered algebra and the counit}

We use the linear isomorphism $L$ of \eqref{eq:L} to transport the
coalgebra structure of $\HA^\beta$ to $\HH$. Let
\begin{equation}\label{eq:linear-coalgebra}
 \Delta_L=(L\otimes L)\circ\Delta_\beta\circ L^{-1},
 \qquad
 \eps_L=\eps\circ L^{-1}.
\end{equation}
We endow $\HH\otimes_\K\HH$ with the filtration
\[
 F_n(\HH\otimes_\K\HH)
 =
 \sum_{i+j\leq n}F_i\HH\otimes_\K F_j\HH.
\]

\begin{proposition}\label{prop:filtered-coalgebra}
The following assertions hold.
\begin{enumerate}
\item[(a)] The maps $\Delta_L$ and $\eps_L$
endow $\HH$ with the structure of a coassociative
counital coalgebra.

\item[(b)] For each $n\geq0$, we have
\[
 \Delta_L(F_n\HH)
 \subseteq
 \sum_{i+j\leq n}F_i\HH\otimes_\K F_j\HH.
\]
In particular, $\HH$ is a filtered coalgebra.

\item[(c)] The comultiplication and the counit
induced on $\gr_F\HH$ coincide with
$\Delta_{\gr}$ and $\eps_{\gr}$, respectively.
\end{enumerate}
\end{proposition}

\begin{proof}
(a) Both coalgebra identities follow from those for $\Delta_\beta$
and $\eps$ by conjugation with $L$.

(b) By \eqref{eq:linear-coalgebra},
\begin{equation}\label{eq:filtered-comultiplication}
 \Delta_L([M])
 =
 \sum_{[X],[Y]}
 \beta(x,y)^{-1}v^{\chi_0(Y,X)}
 \frac{a_Xa_Y}{a_M}
 g_{X,Y}^M
 [X]\otimes[Y],
\end{equation}
where $x=\dd\,X$ and $y=\dd\,Y$.

If $g_{X,Y}^M\ne0$, then $\lambda(X)+\lambda(Y)=\lambda(M)$.
Thus each summand for $[M]\in F_n\HH$ belongs to $F_n(\HH\otimes_\K\HH)$.

(c) In degree $\lambda(M)$, formula \eqref{eq:filtered-comultiplication}
becomes \eqref{eq:green-graded}. Also $\eps_L([M])=\eps_{\gr}(\sigma_M)$.
\end{proof}

The functional $\eps_L$ vanishes on the $z_c$ and takes the value one
on $\one$. Relation \eqref{eq:adjacent} shows that $\eps_L$ is not
multiplicative if $Q$ is nonempty. In fact there is no choice of
counit compatible with the multiplication in the sense of bialgebras.
Morphisms in $\mathrm{Alg}_{\K}$ are required to preserve the unit.

\begin{proposition}\label{prop:no-counit}

Suppose that $Q_0\ne\varnothing$. Then
\[
 \Hom_{\mathrm{Alg}_{\K}}(\CD,\K)
 =
 \Hom_{\mathrm{Alg}_{\K}}(\HH,\K)
 =\varnothing.
\]
In particular, neither algebra admits a bialgebra structure with
its given multiplication. The same holds for braided bialgebras
in graded vector spaces with counit in $\K$.
\end{proposition}

\begin{proof}
Since $\CD$ is a unital subalgebra of $\HH$,
it suffices to prove the assertion for $\CD$.

Fix a vertex $c\in\wtQ_0$ and let
\[
 z_0=z_c,\qquad
 z_1=z_{\tau c},\qquad
 z_2=z_{\tau^2c}.
\]
By \eqref{eq:adjacent}, we have
\begin{equation}\label{eq:no-counit-adjacent}
 \begin{aligned}
 z_0z_1-q^{-1}z_1z_0
 &=\frac{v^{-1}}{q-1}\one,\\
 z_1z_2-q^{-1}z_2z_1
 &=\frac{v^{-1}}{q-1}\one.
 \end{aligned}
\end{equation}

By \eqref{eq:omega-shifts}, $s_{c,\tau^2c}=q$.
Since $m_{c,\tau^2c}=0$, \eqref{eq:derived-serre} gives
\begin{equation}\label{eq:no-counit-mixed}
 z_0z_2=qz_2z_0.
\end{equation}

Suppose that there is a unital algebra
homomorphism
\[
 \xi\colon\CD\longrightarrow\K.
\]
Let $a_i=\xi(z_i)$ for $i=0,1,2$.
Applying $\xi$ to
\eqref{eq:no-counit-adjacent}, we obtain
\[
 \begin{aligned}
 (1-q^{-1})a_0a_1
 &=\frac{v^{-1}}{q-1},\\
 (1-q^{-1})a_1a_2
 &=\frac{v^{-1}}{q-1}.
 \end{aligned}
\]
In particular, $a_0,a_1$ and $a_2$ are all
nonzero.

However, by \eqref{eq:no-counit-mixed}, we have
\[
 0=\xi(z_0z_2-qz_2z_0)=(1-q)a_0a_2,
\]
a contradiction since $q\ne1$ and $a_0a_2\ne0$.

The last assertion follows from the fact that the
counit of an ordinary or braided bialgebra over $\K$
is a unital $\K$-algebra homomorphism to $\K$.
\end{proof}
Only three consecutive shifts of one simple module enter this argument.
The obstruction is therefore independent of the grading of $Q$.

\section{Derived Hall numbers}\label{sec:all}

Proposition~\ref{prop:leading} determines the terms of highest degree
in $[X]*[Y]$. We now compute all coefficients. Given a morphism
$f\colon X\to M$, we first fix its map on cohomology. The question is
how many lifts of this map have cone isomorphic to $Y$.
The answer involves the kernel, image and cokernel in $\A$.

\subsection{The cohomology of mapping cones}

Let $X,M\in\A$. The grading shift identifies
$\Ext^1_\A(X,\tau^{-1}M)$ with $\Ext^1_\A(\tau X,M)$.
By Lemma~\ref{lem:totalization}(c) we obtain
\[
 \Hom_\D(X,M)\cong\Hom_\A(X,M)\oplus\Ext^1_\A(\tau X,M).
\]
We specify the inclusion of the second summand, including the sign.
Let $\eta\in\Ext^1_\A(\tau X,M)$ be represented by
a short exact sequence
\[
 0\longrightarrow M\xrightarrow{j}E
 \xrightarrow{\pi}\tau X\longrightarrow0.
\]
The associated short exact sequence of dg modules gives a triangle
in $\D$, where we use Lemma~\ref{lem:totalization}(a) to identify
$\iota(\tau X)$ with $X[1]$.
Thus we have
\[
 M\xrightarrow{j}E\xrightarrow{\pi}X[1]
 \xrightarrow{\partial_\eta}M[1].
\]
Let
\[
 \partial(\eta)=-\partial_\eta[-1].
\]
By rotation, we obtain a triangle
\[
 X\xrightarrow{\partial(\eta)}M
 \xrightarrow{j}E\xrightarrow{\pi}X[1].
\]
The map $\eta\mapsto\partial_\eta$ identifies
$\Ext^1_\A(\tau X,M)$ with the kernel of
$H^*\colon\Hom_\D(X[1],M[1])\to\Hom_\A(\tau X,\tau M)$
by Lemma~\ref{lem:totalization}(c), applied to $\tau X,M$ and $r=1$.
Shifting both arguments by $-1$ and multiplying by $-1$ identifies
this kernel with the kernel in \eqref{eq:degree-zero-projection}.
Consequently each morphism $f\colon X\to M$ in $\D$ has a unique
expression
\begin{equation}\label{eq:morphism-decomposition}
 f=\iota(f_0)+\partial(\eta),
 \qquad
 f_0=H^*(f),\quad
 \eta\in\Ext^1_\A(\tau X,M).
\end{equation}

We shall determine the cohomology of the cone of $f$
in terms of $f_0$ and $\eta$.

Let
\[
 U=\ker f_0,\qquad
 R=\im f_0,\qquad
 B=\coker f_0.
\]
Thus we have two short exact sequences in $\A$
\begin{equation}\label{eq:kernel-image}
 \begin{aligned}
 0&\longrightarrow U\xrightarrow{i}X
 \longrightarrow R\longrightarrow0,\\
 0&\longrightarrow R\longrightarrow M
 \xrightarrow{p}B\longrightarrow0.
 \end{aligned}
\end{equation}

\begin{lemma}\label{lem:cone}
Let $f=\iota(f_0)+\partial(\eta)$ be as in
\eqref{eq:morphism-decomposition} and let
\[
 X\xrightarrow{f}M\longrightarrow C_f
 \longrightarrow X[1]
\]
be a triangle in $\D$.
The following assertions hold.
\begin{enumerate}
\item[(a)] There is a short exact sequence
\begin{equation}\label{eq:cone-sequence}
 0\longrightarrow B\longrightarrow H^*(C_f)
 \longrightarrow\tau U\longrightarrow0
\end{equation}
in $\A$. With the sign convention in \eqref{eq:morphism-decomposition},
its extension class is
\[
 p_*(\tau i)^*\eta
 \in\Ext^1_\A(\tau U,B).
\]

\item[(b)] The linear map
\[
 p_*(\tau i)^*\colon
 \Ext^1_\A(\tau X,M)
 \longrightarrow\Ext^1_\A(\tau U,B)
\]
is surjective. Each of its fibres has cardinality
\[
 q^{e_{-1}(X,M)-e_{-1}(U,B)}.
\]
\end{enumerate}
\end{lemma}

\begin{proof}
(a) Taking cohomology of the given triangle yields
an exact sequence
\[
 X\xrightarrow{f_0}M\longrightarrow H^*(C_f)
 \longrightarrow\tau X\xrightarrow{\tau f_0}\tau M.
\]
Since $\tau$ is exact, we have
\[
 \ker(\tau f_0)=\tau U,\qquad
 \coker f_0=B.
\]
This gives the short exact sequence
\eqref{eq:cone-sequence}.

It remains to determine its extension class.
Consider the pullback of $\eta$ along $\tau i$.
We obtain a commutative diagram with exact rows
\[
 \begin{tikzcd}
 0\arrow[r]&
 M\arrow[r]\arrow[d,equal]&
 E'\arrow[r]\arrow[d]&
 \tau U\arrow[r]\arrow[d,"\tau i"]&
 0\\
 0\arrow[r]&
 M\arrow[r,"j"']&
 E\arrow[r,"\pi"']&
 \tau X\arrow[r]&
 0.
 \end{tikzcd}
\]
The upper row represents the extension class
$(\tau i)^*\eta$.

Since $f_0i=0$, the naturality of the connecting
morphism gives
\[
 \begin{aligned}
 f\iota(i)
 &=
 \iota(f_0i)+\partial(\eta)\iota(i)\\
 &=
 \partial((\tau i)^*\eta).
 \end{aligned}
\]
Hence there is a triangle
\[
 U\xrightarrow{f\iota(i)}M
 \longrightarrow E'\longrightarrow U[1].
\]
By the axioms of a triangulated category, the maps
$i$ and $1_M$ extend to a morphism of triangles
\[
 \begin{tikzcd}
 U\arrow[r,"f\iota(i)"]\arrow[d,"i"']&
 M\arrow[r]\arrow[d,equal]&
 E'\arrow[r]\arrow[d]&
 U[1]\arrow[d,"{i[1]}"]\\
 X\arrow[r,"f"']&
 M\arrow[r]&
 C_f\arrow[r]&
 X[1].
 \end{tikzcd}
\]
Taking cohomology, we obtain a commutative diagram
with exact rows
\[
 \begin{tikzcd}
 0\arrow[r]&
 M\arrow[r]\arrow[d,"p"']&
 E'\arrow[r]\arrow[d]&
 \tau U\arrow[r]\arrow[d,equal]&
 0\\
 0\arrow[r]&
 B\arrow[r]&
 H^*(C_f)\arrow[r]&
 \tau U\arrow[r]&
 0.
 \end{tikzcd}
\]
By the snake lemma, the middle vertical map is
surjective and its kernel is the image of $R$
in $E'$.
In particular,
\[
 H^*(C_f)\cong E'/R.
\]
Thus the lower row is the pushout of the upper
row along $p$.
It follows that the extension class of
\eqref{eq:cone-sequence} is $p_*(\tau i)^*\eta$.

(b) Applying $\Hom_\A(-,M)$ to the short exact
sequence
\[
 0\longrightarrow\tau U\xrightarrow{\tau i}\tau X
 \longrightarrow\tau R\longrightarrow0,
\]
we obtain an exact sequence
\[
 \Ext^1_\A(\tau X,M)
 \xrightarrow{(\tau i)^*}
 \Ext^1_\A(\tau U,M)
 \longrightarrow\Ext^2_\A(\tau R,M).
\]
Since $\A$ is hereditary, we have
\[
 \Ext^2_\A(\tau R,M)=0.
\]
Hence $(\tau i)^*$ is surjective.

Similarly, applying $\Hom_\A(\tau U,-)$ to
\[
 0\longrightarrow R\longrightarrow M
 \xrightarrow{p}B\longrightarrow0,
\]
we obtain an exact sequence
\[
 \Ext^1_\A(\tau U,M)
 \xrightarrow{p_*}
 \Ext^1_\A(\tau U,B)
 \longrightarrow\Ext^2_\A(\tau U,R)=0.
\]
Thus $p_*$ is also surjective.

Consequently, the composite $p_*(\tau i)^*$
is surjective and
\[
 \begin{aligned}
 \dim_k\ker\bigl(p_*(\tau i)^*\bigr)
 &=
 \dim_k\Ext^1_\A(\tau X,M)
 -\dim_k\Ext^1_\A(\tau U,B)\\
 &=
 e_{-1}(X,M)-e_{-1}(U,B).
 \end{aligned}
\]
Since each fibre is a coset of the kernel,
the assertion follows.
\end{proof}

\begin{remark}
If $f_0$ is injective, then $H^*(C_f)\cong\coker f_0$.
If $f_0$ is surjective, then $H^*(C_f)\cong\tau\ker f_0$.
In either case $f_0$ determines the isomorphism class of $C_f$.
For $f_0=0$, the sequence \eqref{eq:cone-sequence} represents $\eta$
itself. For example, take $X=U$ and $M=V$ in the notation of
Example~\ref{ex:coefficient}. Every map $U\to V$ induces zero on
cohomology. The zero map has cone $V\oplus\tau U$. The other $q-1$
maps have cone $E$, since $\Ext^1_\A(\tau U,V)\cong k$ and all
nonsplit extensions have middle term $E$.
\end{remark}

\subsection{A formula for the derived Hall numbers}

We retain the notation of the preceding subsection.
By Lemmas~\ref{lem:totalization}(b) and~\ref{lem:cone},
a triangle
\[
 X\xrightarrow{f}M\longrightarrow Y
 \longrightarrow X[1]
\]
in $\D$ gives rise to three short exact sequences
in $\A$
\begin{equation}\label{eq:three-sequences}
 \begin{aligned}
 0&\longrightarrow U\longrightarrow X
   \longrightarrow R\longrightarrow0,\\
 0&\longrightarrow R\longrightarrow M
   \longrightarrow B\longrightarrow0,\\
 0&\longrightarrow B\longrightarrow Y
   \longrightarrow\tau U\longrightarrow0.
 \end{aligned}
\end{equation}
We count the choices in these three sequences separately.
As before, $a_X=|\Aut_\A(X)|$.
For $U,B,Y\in\A$, let
\[
 \Ext^1_\A(\tau U,B)_Y
\]
denote the subset of $\Ext^1_\A(\tau U,B)$
consisting of the extension classes with middle
term isomorphic to $Y$.

We first recall the following counting formula.

\begin{lemma}\label{lem:extension-count}
For $U,B,Y\in\A$, we have
\begin{equation}\label{eq:extension-count}
 \bigl|\Ext^1_\A(\tau U,B)_Y\bigr|
 =
 q^{h_{-1}(U,B)}
 \frac{a_Ba_U}{a_Y}g_{B,\tau U}^Y.
\end{equation}
\end{lemma}

\begin{proof}
Let $\mathcal E$ be the set of pairs $(j,\pi)$
such that
\[
 0\longrightarrow B\xrightarrow{j}Y
 \xrightarrow{\pi}\tau U\longrightarrow0
\]
is exact.

There are $g_{B,\tau U}^Y$ submodules $B'$ of $Y$
such that
\[
 B'\cong B,\qquad Y/B'\cong\tau U.
\]
For each such $B'$, there are $a_B$ choices of
an isomorphism $B\to B'$ and $a_{\tau U}$ choices
of an isomorphism $Y/B'\to\tau U$.
Since $a_{\tau U}=a_U$, we obtain
\[
 |\mathcal E|=g_{B,\tau U}^Ya_Ba_U.
\]

The group $\Aut_\A(Y)$ acts on $\mathcal E$ by
\[
 \gamma\cdot(j,\pi)
 =
 (\gamma j,\pi\gamma^{-1}).
\]
The orbits are in bijection with the elements of
$\Ext^1_\A(\tau U,B)_Y$.

Let $(j,\pi)\in\mathcal E$.
An automorphism $\gamma$ of $Y$ fixes $(j,\pi)$
if and only if
\[
 (\gamma-1_Y)j=0,\qquad
 \pi(\gamma-1_Y)=0.
\]
By exactness, there is a unique morphism
$h\colon\tau U\to B$ such that
\[
 \gamma=1_Y+jh\pi.
\]
Conversely, for each $h\in\Hom_\A(\tau U,B)$,
the endomorphism $1_Y+jh\pi$ is invertible
with inverse $1_Y-jh\pi$, since $\pi j=0$.
Hence
\[
 \begin{aligned}
 |\operatorname{Stab}(j,\pi)|
 &=
 |\Hom_\A(\tau U,B)|\\
 &=
 q^{h_{-1}(U,B)}.
 \end{aligned}
\]
The orbit-stabilizer formula now gives
\[
 \begin{aligned}
 \bigl|\Ext^1_\A(\tau U,B)_Y\bigr|
 &=
 \frac{|\mathcal E|}{a_Y}
 q^{h_{-1}(U,B)}\\
 &=
 q^{h_{-1}(U,B)}
 \frac{a_Ba_U}{a_Y}g_{B,\tau U}^Y.
 \end{aligned}
\]
\end{proof}

In the following theorem lower-case letters denote the dimension
vectors of the corresponding objects. In particular,
$x=\dd\,X$, $u=\dd\,U$ and $b=\dd\,B$.

\begin{theorem}\label{thm:all-coefficients}\label{thm:intro-hall-numbers}
For any $X,Y,M\in\A$, we have
\begin{equation}\label{eq:all-coefficients}
 \begin{aligned}
 F_{X,Y}^M
 =
 \sum_{[U],[R],[B]}
 &q^{P(x,b-u)+\chi_{-1}(u,b)}
 \frac{a_Ua_Ra_B}{a_Xa_Y}\\
 &{}\cdot
 g_{U,R}^X\,g_{B,\tau U}^Y\,g_{R,B}^M.
 \end{aligned}
\end{equation}
The sum runs over the isomorphism classes of
objects $U,R,B$ in $\A$.

Moreover, each nonzero summand satisfies
\[
 x=u+r,\qquad y=b+\tau u,\qquad m=r+b.
\]
In particular,
\begin{equation}\label{eq:kernel-degree}
 \lambda(M)=\lambda(X)+\lambda(Y)-2\lambda(U).
\end{equation}
\end{theorem}

\begin{proof}
By To\"en's formula it suffices to count the elements of
$\Hom_\D(X,M)_Y$.

\emph{The map on cohomology.}
We first count the morphisms $f_0\colon X\to M$
in $\A$ satisfying
\[
 \ker f_0\cong U,\qquad
 \im f_0\cong R,\qquad
 \coker f_0\cong B.
\]
To specify such a morphism, we choose a submodule
$U'$ of $X$ and a submodule $R'$ of $M$ such that
\[
 U'\cong U,\quad X/U'\cong R,\qquad
 R'\cong R,\quad M/R'\cong B.
\]
We then choose an isomorphism
\[
 X/U'\xrightarrow{\ \sim\ }R'.
\]
The composite
\[
 X\longrightarrow X/U'
 \xrightarrow{\ \sim\ }R'
 \longrightarrow M
\]
determines $f_0$ uniquely.
Conversely, each such $f_0$ determines these
submodules and the isomorphism.
Hence the number of these morphisms is
\begin{equation}\label{eq:ordinary-morphism-count}
 g_{U,R}^Xg_{R,B}^Ma_R.
\end{equation}

\emph{Lifts with prescribed cone.} Fix such a morphism $f_0$.
By \eqref{eq:morphism-decomposition}, its lifts
to $\D$ are of the form
\[
 f=\iota(f_0)+\partial(\eta),
 \qquad\eta\in\Ext^1_\A(\tau X,M).
\]
By Lemma~\ref{lem:totalization}(b), the cone of $f$
is isomorphic to $Y$ if and only if
$H^*(C_f)\cong Y$.
By Lemma~\ref{lem:cone}(a), this is equivalent to
\[
 p_*(\tau i)^*\eta\in\Ext^1_\A(\tau U,B)_Y.
\]
It follows from Lemma~\ref{lem:cone}(b) that
the number of such lifts is
\begin{equation}\label{eq:lifts}
 q^{e_{-1}(X,M)-e_{-1}(U,B)}
 \bigl|\Ext^1_\A(\tau U,B)_Y\bigr|.
\end{equation}

\emph{The coefficient.} Multiply \eqref{eq:ordinary-morphism-count}
by the number in \eqref{eq:lifts} and sum over $[U],[R],[B]$.
Using \eqref{eq:extension-count} and
$h_{-1}(U,B)-e_{-1}(U,B)=\chi_{-1}(u,b)$, we obtain
\begin{equation}\label{eq:derived-morphism-count}
 \begin{aligned}
 |\Hom_\D(X,M)_Y|
 =
 q^{e_{-1}(X,M)}
 \sum_{[U],[R],[B]}
 &q^{\chi_{-1}(u,b)}
 \frac{a_Ua_Ra_B}{a_Y}\\
 &{}\cdot
 g_{U,R}^Xg_{B,\tau U}^Yg_{R,B}^M.
 \end{aligned}
\end{equation}

On the other hand, by
\eqref{eq:derived-automorphism-count} and
\eqref{eq:leading-cancellation}, we have
\[
 \begin{aligned}
 \frac{q^{e_{-1}(X,M)}\{X,M\}}
      {|\Aut_\D(X)|\{X,X\}}
 &=
 \frac{q^{e_{-1}(X,M)}\{X,M\}}
      {q^{e_{-1}(X,X)}a_X\{X,X\}}\\
 &=
 \frac{q^{P(x,m)-P(x,x)}}{a_X}\\
 &=
 \frac{q^{P(x,m-x)}}{a_X}.
 \end{aligned}
\]
Thus To\"en's formula gives
\[
 \begin{aligned}
 F_{X,Y}^M
 =
 \sum_{[U],[R],[B]}
 &q^{P(x,m-x)+\chi_{-1}(u,b)}
 \frac{a_Ua_Ra_B}{a_Xa_Y}\\
 &{}\cdot
 g_{U,R}^Xg_{B,\tau U}^Yg_{R,B}^M.
 \end{aligned}
\]

If $g_{U,R}^Xg_{B,\tau U}^Yg_{R,B}^M\ne0$, then
\[
 x=u+r,\qquad y=b+\tau u,\qquad m=r+b.
\]
In particular, $m-x=b-u$.
This proves \eqref{eq:all-coefficients}.

Finally, since $\htg(\tau u)=\htg(u)$, we have
\[
 \begin{aligned}
 \lambda(M)
 &=
 \htg(r)+\htg(b)\\
 &=
 \htg(x)+\htg(y)-2\htg(u)\\
 &=
 \lambda(X)+\lambda(Y)-2\lambda(U).
 \end{aligned}
\]
This proves \eqref{eq:kernel-degree}.
\end{proof}

\begin{remark}\label{rem:leading-coefficient}
The summands with $\dim_k U=t$ contribute in degree
$\lambda(X)+\lambda(Y)-2t$. For $U=0$, the sequences
\eqref{eq:three-sequences} give $R\cong X$ and $B\cong Y$.
In this case \eqref{eq:all-coefficients} reduces to
$F_{X,Y}^M=q^{P(x,y)}g_{X,Y}^M$, as in Proposition~\ref{prop:leading}.
\end{remark}

\begin{example}
We return to Example~\ref{ex:coefficient}.
Let
\[
 U=S_{Q_1},\qquad V=S_T,\qquad
 X=U\oplus V,\qquad Y=\tau U.
\]
We compute the derived Hall number $F_{X,Y}^V$
using Theorem~\ref{thm:all-coefficients}.

Since
\[
 \lambda(X)=2,\qquad
 \lambda(Y)=\lambda(V)=1,
\]
it follows from \eqref{eq:kernel-degree} that
the kernel of $f_0\colon X\to V$ has dimension one.
Since $Y=\tau U$ is simple, the third exact
sequence in \eqref{eq:three-sequences} shows that
the kernel is isomorphic to $U$ and the cokernel
is zero. Hence the image is isomorphic to $V$.

Thus the only nonzero summand in
\eqref{eq:all-coefficients} corresponds to
\[
 (U,R,B)=(U,V,0).
\]
In this case,
\[
 g_{U,V}^{U\oplus V}
 =g_{0,\tau U}^{\tau U}
 =g_{V,0}^V=1.
\]
Moreover, $P(X,U)=0$ and
\[
 a_U=a_V=a_Y=q-1,\qquad a_X=(q-1)^2.
\]
Consequently,
\[
 \begin{aligned}
 F_{X,Y}^V
 &=
 q^{-P(X,U)}\frac{a_Ua_V}{a_Xa_Y}\\
 &=
 \frac{(q-1)^2}{(q-1)^3}\\
 &=\frac{1}{q-1}.
 \end{aligned}
\]
This agrees with the computation in
Example~\ref{ex:coefficient}.
\end{example}

\subsection{The product in terms of Green's comultiplication}

Two of the Hall numbers in \eqref{eq:all-coefficients} come from
Green's comultiplication and the third from Hall multiplication.
To express the sum over $[U]$ we use Green's form
on $\HA$, defined by
\[
 (u_X,u_Y)_G=\frac{\delta_{[X],[Y]}}{a_X}.
\]
It induces a bilinear form on $\HA\otimes_\K\HA$
given by
\[
 (f_1\otimes f_2,g_1\otimes g_2)_G
 =
 (f_1,g_1)_G(f_2,g_2)_G.
\]
By the definitions of the Hall multiplication and
Green's comultiplication, we have
\begin{equation}\label{eq:adjoint}
 (f*_0g,h)_G=(f\otimes g,\Delta_0(h))_G
\end{equation}
for all $f,g,h\in\HA$.
Indeed, for $X,Y,M\in\A$, both sides of
\eqref{eq:adjoint} are equal to
\[
 v^{\chi_0(Y,X)}\frac{g_{X,Y}^M}{a_M}
\]
when $f=u_X$, $g=u_Y$ and $h=u_M$.

It is convenient to remove the Euler factors from the
comultiplication and the multiplication. For $a,b\in\Lambda^+$, let
\[
 D_{a,b}(f)
 =
 v^{-\chi_0(b,a)}(\Delta_0 f)_{a,b}.
\]
Thus, by \eqref{eq:green-comultiplication},
\begin{equation}\label{eq:ordinary-coproduct}
 D_{a,b}(u_M)
 =
 \sum_{\substack{[X],[Y]\\
                  \dd\,X=a,\ \dd\,Y=b}}
 \frac{a_Xa_Y}{a_M}g_{X,Y}^M\,u_X\otimes u_Y.
\end{equation}
For homogeneous elements $f,g\in\HA$ of degrees
$x,y$, respectively, let
\[
 m_0(f,g)=v^{-\chi_0(y,x)}f*_0g.
\]
In particular,
\[
 m_0(u_X,u_Y)=\sum_{[M]}g_{X,Y}^Mu_M.
\]
Thus $m_0$ is the untwisted Hall multiplication.

The grading shift $\tau$ induces an algebra
automorphism of $\HA$ given by
\[
 \tau u_X=u_{\tau X}.
\]
Since $\tau$ is an exact autoequivalence of $\A$,
it preserves the Hall numbers and the Euler form.
Moreover,
\[
 (\tau f,\tau g)_G=(f,g)_G
\]
for all $f,g\in\HA$.

\begin{corollary}\label{cor:green-product}
Let $f,g\in\HA$ be homogeneous elements of degrees
$x,y$, respectively.
For each $u\in\Lambda^+$ such that
\[
 r=x-u\in\Lambda^+,\qquad
 b=y-\tau u\in\Lambda^+,
\]
let
\[
 D_{u,r}(f)=\sum f_1\otimes f_2,\qquad
 D_{b,\tau u}(g)=\sum g_1\otimes g_2.
\]
Then
\begin{equation}\label{eq:green-product}
 \begin{aligned}
 L(f)*L(g)
 =
 v^{\chi_\D(y,x)}
 \sum_u
 &q^{P(x,b-u)+\chi_{-1}(u,b)}\\
 &{}\cdot\sum
 (\tau f_1,g_2)_G
 L\bigl(m_0(f_2,g_1)\bigr).
 \end{aligned}
\end{equation}
The inner sum runs over the terms of the two
coproducts above.
\end{corollary}

\begin{proof}
By bilinearity, it suffices to consider the case
$f=u_X$ and $g=u_Y$.

By \eqref{eq:ordinary-coproduct}, we have
\[
 D_{u,r}(u_X)
 =
 \sum_{\substack{[U],[R]\\
                  \dd\,U=u,\ \dd\,R=r}}
 \frac{a_Ua_R}{a_X}g_{U,R}^X
 u_U\otimes u_R
\]
and
\[
 D_{b,\tau u}(u_Y)
 =
 \sum_{\substack{[B],[U']\\
                  \dd\,B=b,\ \dd\,U'=\tau u}}
 \frac{a_Ba_{U'}}{a_Y}g_{B,U'}^Y
 u_B\otimes u_{U'}.
\]
By the definition of the Green form,
\[
 (\tau u_U,u_{U'})_G
 =
 \begin{cases}
  1/a_U&\text{if }U'\cong\tau U,\\
  0&\text{otherwise}.
 \end{cases}
\]
Thus only the terms with $U'\cong\tau U$
contribute to the right-hand side of
\eqref{eq:green-product}.

Since $a_{\tau U}=a_U$, the corresponding
coefficient is
\[
 \begin{aligned}
 &\frac{a_Ua_R}{a_X}g_{U,R}^X
 \frac{a_Ba_U}{a_Y}g_{B,\tau U}^Y
 \frac1{a_U}\\
 &\qquad=
 \frac{a_Ua_Ra_B}{a_Xa_Y}
 g_{U,R}^Xg_{B,\tau U}^Y.
 \end{aligned}
\]
Moreover,
\[
 L\bigl(m_0(u_R,u_B)\bigr)
 =
 \sum_{[M]}g_{R,B}^M[M].
\]
It follows from Theorem~\ref{thm:all-coefficients}
that the right-hand side of \eqref{eq:green-product}
is equal to
\[
 v^{\chi_\D(y,x)}
 \sum_{[M]}F_{X,Y}^M[M]
 =
 [X]*[Y].
\]
This proves the assertion.
\end{proof}

\begin{remark}
The summand corresponding to $u=0$ in
\eqref{eq:green-product} is
\[
 \begin{aligned}
 v^{\chi_\D(y,x)}q^{P(x,y)}L(m_0(f,g))
 &=
 q^{P(x,y)}
 v^{\chi_\D(y,x)-\chi_0(y,x)}
 L(f*_0g)\\
 &=L(f*_\beta g).
 \end{aligned}
\]
Consequently, the remaining summands give an
explicit expression for the difference
\[
 L(f)*L(g)-L(f*_\beta g)
\]
in Corollary~\ref{cor:lower-terms}.
\end{remark}

\section{A presentation by primitive elements}\label{sec:primitive}

For an arbitrary grading of $Q$, the shifts of the simple modules
generate the subalgebra $\CD$ of Section~\ref{sec:serre}.
To obtain a presentation of $\HH$ we use the primitive elements
of $\HA$. We first compute the product of their images under $L$.
We then apply the theorem of Sevenhant and Van den Bergh.

\subsection{Primitive elements and Green's form}
A homogeneous element $f\in\HA$ of positive degree
is called \emph{primitive} if
\[
 \Delta_0(f)=f\otimes\one+\one\otimes f.
\]
For each $x\in\Lambda^+\setminus\{0\}$, let
$\mathcal P_x$ denote the subspace of primitive
elements of degree $x$. These elements are also called
\emph{cuspidal functions} in the realization of $\HA$ by functions
on isomorphism classes \cite[Section~3.2]{BS}.

Since $\beta(x,0)=\beta(0,x)=1$, it follows from
\eqref{eq:twisted-comultiplication} that $f$ is
primitive with respect to $\Delta_0$ if and only
if it is primitive with respect to $\Delta_\beta$.

\begin{lemma}\label{lem:primitive-orthogonal}
Let $f\in\HA$ be a homogeneous element of positive
degree. Then the following conditions are equivalent.
\begin{enumerate}
\item[(a)] $f$ is primitive.
\item[(b)] $(f,g*_0h)_G=0$ for all homogeneous
elements $g,h\in\HA$ of positive degree.
\item[(c)] $(f,g*_\beta h)_G=0$ for all homogeneous
elements $g,h\in\HA$ of positive degree.
\end{enumerate}
\end{lemma}

\begin{proof}
Suppose that $f$ is primitive.
By \eqref{eq:adjoint}, we have
\[
 \begin{aligned}
 (f,g*_0h)_G
 &=
 (\Delta_0(f),g\otimes h)_G\\
 &=
 (f,g)_G(\one,h)_G
 +(\one,g)_G(f,h)_G\\
 &=0.
 \end{aligned}
\]
Here the last equality follows from the assumption
that $g$ and $h$ have positive degree.

Conversely, suppose that (b) holds.
Let
\[
 \overline\Delta_0(f)
 =
 \Delta_0(f)-f\otimes\one-\one\otimes f.
\]
By \eqref{eq:adjoint}, we have
\[
 (\overline\Delta_0(f),g\otimes h)_G=0
\]
for all homogeneous elements $g,h$ of positive
degree.
Since the Green form is nondegenerate on each
homogeneous component, we obtain
\[
 \overline\Delta_0(f)=0.
\]
Thus $f$ is primitive.

Finally, for homogeneous elements $g$ and $h$,
the products $g*_0h$ and $g*_\beta h$ differ by
a nonzero scalar. Hence (b) and (c) are equivalent.
\end{proof}

\subsection{Products of primitive elements in the derived Hall algebra}

For two primitive elements, all terms of lower degree in
\eqref{eq:green-product} reduce to a scalar multiple of the unit.

\begin{lemma}\label{lem:primitive-product}
Let $f,g\in\HA$ be primitive elements of degrees
$x,y$, respectively.
Then
\begin{equation}\label{eq:primitive-product}
 L(f)*L(g)
 =
 L(f*_\beta g)
 +
 v^{\chi_\D(y,x)}q^{-P(x,x)}
 (\tau f,g)_G\one.
\end{equation}
In particular, if $(\tau f,g)_G=0$, then
\[
 L(f)*L(g)=L(f*_\beta g).
\]
\end{lemma}

\begin{proof}
The term for $u=0$ in \eqref{eq:green-product} is $L(f *_\beta g)$.
Suppose $u\ne0$. Since $f$ and $g$ are primitive, the only possible
nonzero terms in the two comultiplications are
\[
 D_{x,0}(f)=f\otimes\one,\qquad
 D_{0,y}(g)=\one\otimes g .
\]
Thus $u=x$, $y=\tau x$ and $r=b=0$. Since $P(x,-x)=-P(x,x)$
and $\chi_{-1}(x,0)=0$, this gives the term
\[
 v^{\chi_\D(y,x)}q^{-P(x,x)}(\tau f,g)_G\one .
\]
If $y\ne\tau x$, the pairing $(\tau f,g)_G$ is zero.
This proves \eqref{eq:primitive-product}.
\end{proof}

\begin{example}\label{ex:primitive-simple}
Let $c\in\wtQ_0$ and let
\[
 f=u_{S_c},\qquad g=u_{S_{\tau c}}.
\]
Both $f$ and $g$ are primitive.
Since $\tau f=g$, we have
\[
 (\tau f,g)_G=(g,g)_G=\frac1{q-1},
 \qquad
 (\tau g,f)_G=0.
\]
Moreover,
\[
 P(e_c,e_c)=0,\qquad
 \chi_\D(S_{\tau c},S_c)=-1.
\]
By Lemma~\ref{lem:primitive-product},
\[
 \begin{aligned}
 z_cz_{\tau c}
 &=
 L(f*_\beta g)+\frac{v^{-1}}{q-1}\one,\\
 z_{\tau c}z_c
 &=
 L(g*_\beta f).
 \end{aligned}
\]
Since $f*_\beta g=q^{-1}g*_\beta f$, we obtain
\[
 z_cz_{\tau c}-q^{-1}z_{\tau c}z_c
 =
 \frac{v^{-1}}{q-1}\one.
\]
Thus \eqref{eq:adjacent} is a special case of
\eqref{eq:primitive-product}.
\end{example}

We also need the following consequence of
Corollary~\ref{cor:green-product}.

\begin{lemma}\label{lem:primitive-word}
Let $f_1,\ldots,f_l$ be homogeneous primitive
elements of $\HA$.
Suppose that
\[
 (\tau f_i,f_j)_G=0
 \qquad\text{for all }1\leq i<j\leq l.
\]
Then
\begin{equation}\label{eq:lifted-word}
 L(f_1)*\cdots*L(f_l)
 =
 L(f_1*_\beta\cdots *_\beta f_l).
\end{equation}
\end{lemma}

\begin{proof}
We proceed by induction on $l$.
The assertion is clear for $l=1$.
For $l=2$, it follows from
Lemma~\ref{lem:primitive-product}.

Suppose that $l\geq3$ and let
\[
 h=f_1*_\beta\cdots *_\beta f_{l-1}.
\]
By the induction hypothesis,
\[
 L(f_1)*\cdots*L(f_{l-1})=L(h).
\]
It remains to show that
\[
 L(h)*L(f_l)=L(h*_\beta f_l).
\]

By Lemma~\ref{lem:twisted-green}, we have
\[
 \Delta_\beta(h)
 =
 \prod_{i=1}^{l-1}
 (f_i\otimes\one+\one\otimes f_i),
\]
where the product is taken in
$\HA^\beta\otimes_\rho\HA^\beta$.
Expanding this product, we see that each term is
a scalar multiple of a tensor
\[
 (f_{i_1}*_\beta\cdots *_\beta f_{i_s})
 \otimes
 (f_{j_1}*_\beta\cdots *_\beta f_{j_t}),
\]
where
\[
 i_1<\cdots<i_s,\qquad
 j_1<\cdots<j_t
\]
and
\[
 \{i_1,\ldots,i_s\}\sqcup\{j_1,\ldots,j_t\}
 =
 \{1,\ldots,l-1\}.
\]
Here an empty product is understood to be $\one$.

By \eqref{eq:twisted-comultiplication}, the same
description holds for each $D_{u,r}(h)$, up to
a nonzero scalar.

We now apply Corollary~\ref{cor:green-product}
to $h$ and $f_l$.
Since $f_l$ is primitive, every summand with
$u\ne0$ contains a factor of the form
\[
 \bigl(
 \tau(f_{i_1}*_\beta\cdots *_\beta f_{i_s}),
 f_l
 \bigr)_G
\]
with $s\geq1$.

If $s=1$, this factor is zero by assumption.
If $s\geq2$, it is also zero by
Lemma~\ref{lem:primitive-orthogonal}.
Indeed, $\tau$ preserves the ordinary Hall
multiplication, and the twist by $\beta$ only
changes the product by a nonzero scalar.

Thus all the summands with $u\ne0$ vanish.
The remaining summand is $L(h*_\beta f_l)$.
This completes the induction.
\end{proof}

\subsection{The presentation of Sevenhant and Van den Bergh}

We recall the presentation of the twisted Ringel--Hall algebra
\cite{SV} and explain its use for the infinite quiver $\wtQ$.
See also \cite[Sections~3.2--3.3]{BS}.

For each $x\in\Lambda^+\setminus\{0\}$, choose
a basis of $\mathcal P_x$.
Denote the union of these bases by
\[
 \{f_i\mid i\in J\}
\]
and let
\[
 x_i=\deg_\Lambda f_i,\qquad
 a_{ij}=(x_i,x_j)_0.
\]
For each $c\in\wtQ_0$, we choose $u_{S_c}$ as
the basis element of $\mathcal P_{e_c}$.

We choose these bases so that the $f_i$ are pairwise orthogonal
for Green's form and $\tau$ permutes them.
Indeed, each homogeneous component of $\HA$ is finite-dimensional,
and Green's form is positive definite for the embedding
$\K\subseteq\mathbb R$ given by $v=\sqrt q$.
Since the dimension vectors in $\Lambda^+$ have
finite support, we have
\[
 \tau^n x\ne x
 \qquad
 (0\ne x\in\Lambda^+,\ 0\ne n\in\Z).
\]
For each $\tau$-orbit in
$\Lambda^+\setminus\{0\}$, choose a representative
$x$ and an orthogonal basis of $\mathcal P_x$.
The images of this basis under $\tau^n$, $n\in\Z$,
give orthogonal bases of the spaces
$\mathcal P_{\tau^nx}$.

An index $i\in J$ is called \emph{real} if
$a_{ii}=2$.

\begin{proposition}[Sevenhant--Van den Bergh]
\label{prop:ordinary-primitive}
With the above notation, the following assertions
hold.
\begin{enumerate}
\item[(a)] We have
\[
 a_{ij}\leq0\qquad(i\ne j).
\]
An index $i$ is real if and only if
$f_i=u_{S_c}$ for some $c\in\wtQ_0$.
For all other indices $i$, we have $a_{ii}\leq0$.

\item[(b)] The algebra $\HA$ is generated by the
elements $f_i$, $i\in J$, subject to the relations
\begin{equation}\label{eq:sv-commute}
 f_if_j-f_jf_i=0
 \qquad(i\ne j,\ a_{ij}=0)
\end{equation}
and
\begin{equation}\label{eq:sv-serre}
 \sum_{l=0}^{N}(-1)^l\qbin{N}{l}
 f_i^{N-l}f_jf_i^l=0
 \qquad
 (i\text{ real},\ a_{ij}<0,\ N=1-a_{ij}).
\end{equation}
Here the multiplication is given by $*_0$.
\end{enumerate}
\end{proposition}

\begin{proof}
We first work over $\mathbb C$ on a finite full subquiver $Q_I$.
The theorem of Sevenhant and Van den Bergh \cite{SV} gives the
presentation in (b) and the inequalities $a_{ij}\leq0$ for $i\ne j$.
See also \cite[Sections~3.2--3.3, Theorem~3.2]{BS}.
If one uses the convention with the quotient first, both the product
and the order of the factors in the coproduct are reversed.
The primitive subspaces are unchanged. Reversing the words in
\eqref{eq:sv-serre} and replacing $l$ by $N-l$ multiplies the
polynomial by $(-1)^N$, so the presentation holds in our convention.

Since $Q$ has no loops, neither does $Q_I$.
For every $c\in I$, we have $(e_c,e_c)_0=2$ and
$\mathcal P_{e_c}=\mathbb C u_{S_c}$ over $\mathbb C$.
If $x_i$ is not the dimension vector of a simple module, then
the index $i$ is distinct from every index of degree $e_c$. Hence
\[
 (x_i,e_c)_0\leq0
 \qquad\text{for all }c\in I.
\]
Writing $x_i=\sum_c x_{i,c}e_c$, we obtain
\[
 (x_i,x_i)_0
 =
 \sum_c x_{i,c}(x_i,e_c)_0
 \leq0.
\]

Next, the presentation is independent of the
choice of basis in each primitive subspace of
dimension greater than one.
Indeed, the relations \eqref{eq:sv-commute} are
bilinear in the generators, and the relations
\eqref{eq:sv-serre} are linear in $f_j$.
The generator $f_i$ in \eqref{eq:sv-serre}
corresponds to a simple module.

The result over $\K$ follows from the corresponding
result over $\mathbb C$.
Indeed, each primitive subspace is the kernel of
a linear map defined over $\K$.
Thus the formation of primitive subspaces commutes
with extension of scalars from $\K$ to $\mathbb C$.
A homomorphism of $\K$-algebras which becomes an
isomorphism after extension of scalars to $\mathbb C$
is already an isomorphism over $\K$.

Finally, let $I$ be a finite subset of $\wtQ_0$.
Recall that $\A_I$ is closed under subobjects,
quotients and extensions in $\A$.
Hence the Hall multiplication and Green's
comultiplication on $\mathcal H_{\tw}(\A_I)$
agree with the restrictions of those on $\HA$.

For each $x\in\Lambda^+$, we may choose $I$ such
that $\supp x\subseteq I$.
Then the homogeneous component of degree $x$ and
its primitive subspace can be computed in
$\mathcal H_{\tw}(\A_I)$. In particular, the chosen $f_i$ with
$\supp x_i\subseteq I$ generate $\mathcal H_{\tw}(\A_I)$.
These subalgebras exhaust $\HA$.
Moreover, each relation among the $f_i$ involves
only finitely many dimension vectors.
Their supports are contained in a finite full
subquiver of $\wtQ$.
The assertions therefore follow from the finite
quiver case.
\end{proof}

We next describe the relations after twisting
the multiplication by $\beta$.
For $i,j\in J$, let
\[
 s_{ij}=s(x_i,x_j)
 =\frac{\beta(x_i,x_j)}{\beta(x_j,x_i)}.
\]

\begin{corollary}\label{cor:twisted-primitive}
The algebra $\HA^\beta$ is generated by the
elements $f_i$, $i\in J$, subject to the relations
\begin{equation}\label{eq:twisted-primitive-commute}
 f_if_j-s_{ij}f_jf_i=0
 \qquad(i\ne j,\ a_{ij}=0)
\end{equation}
and
\begin{equation}\label{eq:twisted-primitive-serre}
 \sum_{l=0}^{N}(-s_{ij})^l\qbin{N}{l}
 f_i^{N-l}f_jf_i^l=0
 \qquad
 (i\text{ real},\ a_{ij}<0,\ N=1-a_{ij}).
\end{equation}
Here the multiplication is given by $*_\beta$.
\end{corollary}

\begin{proof}
By \eqref{eq:word-twist}, each ordered product of the $f_i$ is
multiplied by a nonzero scalar. Hence these elements still generate.
For $a_{ij}=0$ the two products acquire the factors $\beta(x_i,x_j)$
and $\beta(x_j,x_i)$. This gives \eqref{eq:twisted-primitive-commute}.
For the word $f_i^{N-l}f_jf_i^l$ the factor is
\[
 \beta(x_i,x_i)^{\binom N2}\beta(x_i,x_j)^N s_{ij}^{-l}.
\]
This gives \eqref{eq:twisted-primitive-serre}. Both families are
homogeneous in $\Lambda^+$. Twisting by $\beta^{-1}$ and arguing
as in Lemma~\ref{lem:twisted-serre} proves that they suffice.
\end{proof}

\subsection{The presentation of the derived Hall algebra}

We now determine which of the preceding relations acquire a constant
term on passing from $f_i$ to $L(f_i)$.

\begin{theorem}\label{thm:cuspidal}\label{thm:intro-primitive}
Let $Q$ be a finite acyclic graded quiver. Fix the bases of the
$\mathcal P_x$ chosen above. For $i,j\in J$, let
\[
 Z_i=L(f_i),\qquad
 k_{ij}=
 v^{\chi_\D(x_j,x_i)}
 q^{-P(x_i,x_i)}(\tau f_i,f_j)_G.
\]
Then the twisted derived Hall algebra
$\HH=\HD$ is generated by the elements
$Z_i$, $i\in J$, subject to the following relations.
\begin{enumerate}
\item[(a)] For $i\ne j$ with $a_{ij}=0$,
\begin{equation}\label{eq:cuspidal-comm}
 Z_iZ_j-s_{ij}Z_jZ_i
 =
 (k_{ij}-s_{ij}k_{ji})\one.
\end{equation}

\item[(b)] For $a_{ii}=2$ and $a_{ij}<0$,
\begin{equation}\label{eq:cuspidal-serre}
 \sum_{l=0}^{N}(-s_{ij})^l
 \qbin{N}{l}Z_i^{N-l}Z_jZ_i^l=0,
 \qquad N=1-a_{ij}.
\end{equation}
\end{enumerate}
Here all products are taken in $\HH$.
\end{theorem}

\begin{proof}
\emph{The relations.}
We first verify the commutation relations.
Suppose that $i\ne j$ and $a_{ij}=0$.
By Lemma~\ref{lem:primitive-product}, we have
\[
 \begin{aligned}
 Z_iZ_j&=L(f_i*_\beta f_j)+k_{ij}\one,\\
 Z_jZ_i&=L(f_j*_\beta f_i)+k_{ji}\one.
 \end{aligned}
\]
It follows from \eqref{eq:twisted-primitive-commute}
that
\[
 \begin{aligned}
 Z_iZ_j-s_{ij}Z_jZ_i
 &=
 L(f_i*_\beta f_j-s_{ij}f_j*_\beta f_i)\\
 &\quad+(k_{ij}-s_{ij}k_{ji})\one\\
 &=
 (k_{ij}-s_{ij}k_{ji})\one.
 \end{aligned}
\]
This proves \eqref{eq:cuspidal-comm}.

Suppose now that $i$ is real and $a_{ij}<0$.
By Proposition~\ref{prop:ordinary-primitive}(a),
we have $f_i=u_{S_c}$ for some $c\in\wtQ_0$.
In particular,
\[
 (\tau f_i,f_i)_G=0.
\]

If $j$ is real, then $f_j=u_{S_d}$ for some
$d\in\wtQ_0$.
Since $a_{ij}<0$, there is an arrow between
$c$ and $d$ in $\wtQ$.
As $Q$ has no loops, the vertices $c$ and $d$
correspond to distinct vertices of $Q$.
Hence
\[
 \tau c\ne d,\qquad \tau d\ne c.
\]
It follows that
\[
 (\tau f_i,f_j)_G=(\tau f_j,f_i)_G=0.
\]

If $j$ is not real, then
\[
 \htg(x_j)>1=\htg(x_i).
\]
Since $\tau$ preserves the height of dimension
vectors, the same equalities hold in this case.
Consequently,
\[
 (\tau f_i,f_j)_G
 =
 (\tau f_j,f_i)_G
 =
 (\tau f_i,f_i)_G=0.
\]

For each $0\leq l\leq N$, the factors of the
product $f_i^{N-l}f_jf_i^l$ therefore satisfy
the hypothesis of Lemma~\ref{lem:primitive-word}.
Hence
\[
 Z_i^{N-l}Z_jZ_i^l
 =
 L(f_i^{N-l}f_jf_i^l),
\]
where the product on the right is taken with respect to $*_\beta$.
Applying $L$ to \eqref{eq:twisted-primitive-serre} now gives
\eqref{eq:cuspidal-serre}.

\emph{Generation.} We next show that the $Z_i$ generate $\HH$.
Let
\[
 d_i=\htg(x_i).
\]
Since $f_i$ is homogeneous of degree $x_i$, we
have $Z_i\in F_{d_i}\HH$.
Its image in $F_{d_i}\HH/F_{d_i-1}\HH$ is
$\Theta(f_i)$.

By Theorem~\ref{thm:associated-graded-hall}
and Corollary~\ref{cor:twisted-primitive},
the elements $\Theta(f_i)$ generate $\gr_F\HH$.
We show by induction on $n$ that $F_n\HH$ is
spanned by the products
\begin{equation}\label{eq:weighted-products}
 Z_{i_1}\cdots Z_{i_l},
 \qquad
 d_{i_1}+\cdots+d_{i_l}\leq n.
\end{equation}
For $n=0$, the assertion follows from
$F_0\HH=\K\one$.

Let $n\geq1$ and $h\in F_n\HH$.
The image of $h$ in $F_n\HH/F_{n-1}\HH$
is a linear combination of products
\[
 \Theta(f_{i_1})\cdots\Theta(f_{i_l}),
 \qquad
 d_{i_1}+\cdots+d_{i_l}=n.
\]
Replacing each $\Theta(f_{i_j})$ by $Z_{i_j}$
in this linear combination, we obtain an element
$h'\in F_n\HH$ such that
\[
 h-h'\in F_{n-1}\HH.
\]
The assertion now follows from the induction
hypothesis.
In particular, the $Z_i$ generate $\HH$.

\emph{Completeness of the relations.}
We use the filtration argument of Proposition~\ref{prop:lifted},
giving each generator its own weight.
Let $R'$ be the algebra with generators $T_i$,
$i\in J$, and relations \eqref{eq:cuspidal-comm}
and \eqref{eq:cuspidal-serre}, with $Z_i$
replaced by $T_i$.
For each $n\geq0$, let $W_nR'$ be the subspace
spanned by the products
\[
 T_{i_1}\cdots T_{i_l},
 \qquad
 d_{i_1}+\cdots+d_{i_l}\leq n.
\]
We include the empty product and let $W_{-1}R'=0$.
Then $W_\bullet R'$ is an exhaustive
multiplicative filtration.

By the above argument, the assignment
$T_i\mapsto Z_i$ induces a surjective algebra
homomorphism
\[
 \xi\colon R'\longrightarrow\HH.
\]
Moreover, by \eqref{eq:weighted-products}, we have
\[
 \xi(W_nR')=F_n\HH
 \qquad\text{for all }n\geq0.
\]
Hence $\xi$ induces a surjective homomorphism
of graded algebras
\[
 \gr\xi\colon\gr_W R'
 \longrightarrow\gr_F\HH.
\]

Let $\overline T_i$ be the image of $T_i$ in
$W_{d_i}R'/W_{d_i-1}R'$. Since $d_i,d_j>0$, the constant term in
\eqref{eq:cuspidal-comm} vanishes in degree $d_i+d_j$.
Relation \eqref{eq:cuspidal-serre} is homogeneous for the given weights.
By Corollary~\ref{cor:twisted-primitive}, there are surjections
\[
 \HA^\beta\xrightarrow{\ \psi\ }\gr_W R'
 \xrightarrow{\ \gr\xi\ }\gr_F\HH,\qquad
 f_i\longmapsto\overline T_i\longmapsto\Theta(f_i).
\]
Their composite agrees with $\Theta$ on the generators. Hence both
maps are isomorphisms. If $0\ne h\in\ker\xi$, choose $n$ minimal
with $h\in W_nR'$. Then $h+W_{n-1}R'$ is a nonzero element of
$\ker(\gr\xi)$, a contradiction. Thus $\xi$ is an isomorphism.
\end{proof}

\begin{remark}
Since the basis $\{f_i\mid i\in J\}$ is orthogonal
and permuted by $\tau$, we have
\[
 k_{ij}=0
 \qquad\text{unless }f_j=\tau f_i.
\]
Consequently, a nonzero constant term in
\eqref{eq:cuspidal-comm} can occur only when
$f_j=\tau f_i$ or $f_i=\tau f_j$.

When both $f_i$ and $f_j$ correspond to simple modules, the relations in
Theorem~\ref{thm:cuspidal} reduce to those in
Proposition~\ref{prop:lifted}.

If $\wtQ$ is locally Dynkin, then $\CA=\HA$.
Every homogeneous component of height greater than one is then
spanned by products of elements of positive height. By
Lemma~\ref{lem:primitive-orthogonal}, the only nonzero primitive
subspaces are the lines $\K u_{S_c}$.
Thus Theorem~\ref{thm:cuspidal} recovers the
presentation of $\HH$ in Section~\ref{sec:serre}.
\end{remark}

\clearpage
\subsection{The Kronecker quiver}

The next example shows how primitive elements of height two enter
the presentation. For related results on tame quivers and their
Hall algebras see \cite{BG,DR,Hen}.

\begin{example}\label{ex:kronecker}
Let $Q$ be the Kronecker quiver
\[
 \begin{tikzcd}
 1\arrow[r,shift left,"\alpha"]\arrow[r,shift right,"\beta"']&2
 \end{tikzcd}
\]
with both arrows of degree zero. Each component of $\wtQ$ is a
Kronecker quiver. By Theorem~\ref{thm:graph}, $\CD\ne\HH$.

Consider the component on $(1,0)$ and $(2,0)$, with simple modules
$S_1$ and $S_2$. Let $x=e_{(1,0)}+e_{(2,0)}$.
A representation of dimension vector $x$ is given by two scalars
$a,b\in k$. The pair $(0,0)$ gives $S_1\oplus S_2$. Otherwise the
isomorphism class depends only on the point $\lambda=[a:b]\in\mathbb P^1(k)$.
We write $R_\lambda$ for a representative. We have
\[
 \begin{aligned}
 u_{S_1}*_0u_{S_2}&=u_{S_1\oplus S_2},\\
 u_{S_2}*_0u_{S_1}&=v^{-2}
 \left(u_{S_1\oplus S_2}+
 \sum_{\lambda\in\mathbb P^1(k)}u_{R_\lambda}\right).
 \end{aligned}
\]
These two products span $(\CA)_x$. They are linearly independent,
and every product of two homogeneous elements of positive degree
and total dimension vector $x$ lies in their span.
Since $|\mathbb P^1(k)|=q+1$, Lemma~\ref{lem:primitive-orthogonal} gives
\[
 \dim_\K\mathcal P_x
 =\dim_\K(\HA)_x-\dim_\K(\CA)_x=(q+2)-2=q.
\]

Each $R_\lambda$ has a unique nonzero proper submodule, isomorphic
to $S_2$, with quotient $S_1$. Since $a_{R_\lambda}=q-1$, we obtain
\[
 \Delta_0(u_{R_\lambda})=
 u_{R_\lambda}\otimes\one+\one\otimes u_{R_\lambda}
 +v^{-2}(q-1)u_{S_2}\otimes u_{S_1}.
\]
The last term is independent of $\lambda$. Fix $\mu\in\mathbb P^1(k)$.
Then the $q$ elements
\[
 f_\lambda=u_{R_\lambda}-u_{R_\mu},
 \qquad \lambda\in\mathbb P^1(k)\setminus\{\mu\},
\]
are primitive. They are linearly independent by comparison of the
coefficients of the $u_{R_\lambda}$ for $\lambda\ne\mu$.
Thus they form a basis of $\mathcal P_x$.

This basis is not orthogonal. For distinct $\lambda,\nu\ne\mu$,
we have $(f_\lambda,f_\nu)_G=1/(q-1)$. One may retain any one of
these elements and extend it to an orthogonal basis as in
Theorem~\ref{thm:cuspidal}.

Fix $\lambda\ne\mu$ and let $f=f_\lambda$, $Z=L(f)$ and $Z'=L(\tau f)$.
We have $\chi_0(x,x)=1+1-2=0$ and $\chi_b(x,x)=0$ for $b\ne0$.
It follows that
\[
 P(x,x)=0,\qquad \chi_\D(\tau x,x)=0,\qquad s(x,\tau x)=1.
\]
Since $x$ and $\tau x$ have support in distinct components,
$f*_\beta\tau f=\tau f*_\beta f$. Moreover, $(\tau^2f,f)_G=0$.
Lemma~\ref{lem:primitive-product} now gives
\[
 \begin{aligned}
 ZZ'-Z'Z
 &=(\tau f,\tau f)_G\one=(f,f)_G\one\\
 &=\left(\frac1{a_{R_\lambda}}+\frac1{a_{R_\mu}}\right)\one
 =\frac{2}{q-1}\one .
 \end{aligned}
\]
Thus a primitive element of height two and its shift also give
an inhomogeneous commutation relation.
\end{example}

\section*{Acknowledgements}
I am deeply grateful to Professor Bangming Deng for giving me
the opportunity to speak for an hour at his seminar every Thursday.
I thank him for his guidance, helpful suggestions and generous
support throughout the seminar.

I first considered the case $d=1$ while working on a proof of
the naive gluing conjecture of Cooper and Samuelson for annuli
with non-balanced gradings~\cite{Liu}.
This led me to consider the filtration by the total dimension
of cohomology.
The other results of this paper grew out of questions raised
at the seminar.

I also thank Bin Yu and Leizhen Bao for many helpful discussions
at the seminar.
\medskip

\noindent\textbf{Funding}\quad
This work was supported by the Tianyuan Fund for Mathematics of the
National Natural Science Foundation of China (Grant No.~12626617)
and by the Beijing Natural Science Foundation (Grant No.~27A10327).

\medskip
\noindent\textbf{Data availability}\quad
No datasets were generated or analysed in this study.

\clearpage
\begingroup
\small
\renewcommand{\refname}{References}
\phantomsection
\pdfbookmark[1]{References}{references}

\endgroup

\end{document}